\documentclass[12pt]{article}
\usepackage[T1]{fontenc}
\usepackage[utf8]{inputenc}
\usepackage{lmodern}
\usepackage{microtype}
\usepackage[margin=1in]{geometry}
\usepackage{amsmath,amssymb,amsthm,mathtools}
\usepackage{graphicx}
\usepackage[labelsep=none]{caption}
\usepackage[
  colorlinks=true,
  linkcolor=blue,
  citecolor=blue,
  urlcolor=blue
]{hyperref}

\theoremstyle{plain}
\newtheorem{theorem}{Theorem}[section]
\newtheorem{lemma}[theorem]{Lemma}
\newtheorem{assumption}{Assumption}[section]

\theoremstyle{definition}
\newtheorem{definition}[theorem]{Definition}

\theoremstyle{remark}

\newcommand{\R}{\mathbb{R}}

\newcommand{\N}{\mathbb{N}}
\newcommand{\E}{\mathbb{E}}
\newcommand{\Scat}{\mathbb{S}}
\newcommand{\twodots}{\mathrel{{.}\,{.}}\nobreak} 

\newcommand{\dd}{\mathrm{d}}

\newcommand{\abs}[1]{\lvert #1\rvert}
\newcommand{\inner}[2]{\langle #1,#2\rangle}
\def\diag{\hbox{\rm diag}}

\title{Approximation of invariant measures for stochastic differential delay equations with Markovian switching by the semi-implicit Euler–Maruyama method}

\author{
  Wei Liu\thanks{
    Department of Mathematics, Shanghai Normal University, Shanghai, 200234, China.
    Email: weiliu@shnu.edu.cn.
  },
    Can Lv\thanks{
    Department of Mathematics, Shanghai Normal University, Shanghai, 200234, China.
    Email: canlv123@shnu.edu.cn.
  },
    Xinyi Wang\thanks{
    Department of Mathematics, Shanghai Normal University, Shanghai, 200234, China.
    Email: wangxinyi\_0209@163.com.
  }
}

\date{}

\begin{document}

\maketitle

\begin{abstract}
The semi-implicit Euler–Maruyama method is proposed to approximate invariant measures of stochastic differential delay equations with Markovian switching, which are useful modelling tools to describe complex stochastic dynamics that combine memory effects with randomly changing system regimes.  The equation discussed in this paper are allowed to have super-linear terms in their drift coefficient. The existence and uniqueness of invariant measures for the method is proved. Then, the convergence of the numerical invariant measure to the exact one is shown. Numerical examples are provided to demonstrate the theoretical results. This work could be regarded as an extension of [X. Li et al. SIAM J. Numer. Anal. 56(3) (2018), pp. 1435-1455] to the delay case and also could be treated as an generalisation of [J. Bao et al. Nonlinear Anal. 228 (2023), no. 113201] to the super-linear case.
\end{abstract}



\section{Introduction}
\label{sec:introduction}

Stochastic differential equations (SDEs) provide a flexible framework for modelling dynamical systems subject to random perturbations and have been widely used in fields such as finance, biology, physics, and engineering~\cite{Allen2007,Oksendal2003}. However, in many applications, the evolution of a system depends not only on its current state but also on its past states. Stochastic delay differential equations incorporate such memory effects and can therefore provide a more realistic description of systems with delayed responses~\cite{ChenDangHongSong2026,Mohammed1984}. In addition, real-world systems may operate under changing environmental conditions or switch among several modes. Markovian switching captures these random regime changes by allowing the system coefficients to depend on a finite-state Markov chain. This leads naturally to stochastic delay differential equations (SDDEs) with Markovian switching (MS), which combine memory effects with randomly changing system regimes and provide a useful framework for modelling complex stochastic dynamics~\cite{MaoYuan2006,NguyenYinZhu2025}.  

Since Yuan et al. initialised the study on stability in distribution of SDDEs with MS~\cite{YuanZouMao2003}, many scholars have contributed to asymptotic behaviours in the distribution sense of past-dependent stochastic equations with MS.  Du et al. improved the initial result by providing a new sufficient condition~\cite{DuDangDieu2014}. Under some ergodic conditions, Bao et al. investigated invariant measures of some stochastic functional differential equations (SFDEs) with MS~\cite{BaoShaoYuan2023}. Lv et al. studied the stability in distribution of some SDDEs with super-linear coefficient~\cite{LvYouHuMao2026}.

Since explicit forms of stationary distributions of such types of equations are rarely obtained, numerical methods become essential to the applications of those nice theories on the stability in distribution. For a class of SFDEs with MS, Nguyen et al. studied the Euler-Maruyama method to approximate the stationary distributions~\cite{NguyenNguyenNguyen2021}. Via different approaches, Bao et al. also investigated the Euler-Maruyama method to approximate the stationary distributions for a class of SFDEs with MS~\cite{BaoShaoYuan2023}. For both of the two works, the coefficients are required to satisfy the global Lipschitz condtions, which allow the Euler-Maruyama method to work well.

As it is well known that the Euler-Maruyama method may not be good at dealing with super-linear terms in stochastic equations~\cite{HutzenthalerJentzenKloeden2011}, the Euler-Maruyama method may no longer be proper to approximate stationary distributions or invariant measures of SDDEs with MS, whose coefficients contain some super-linear terms. 

However, invariant measures of SDDEs with MS, that have super-linear terms in their coefficients, do have applications. Therefore, finding proper numerical methods, that are able to approximate invariant measures of this type of equations, is important. 

In this paper, we employ the semi-implicit Euler-Maruyama method to approximate invariant measures of this type of equations. One of the main reasons that we prefer the semi-implicit Euler-Maruyama method (also called the backward EM method) is that it has earned a good reputation in handling the super-linearity in different types of stochastic equations. In the next two paragraphs, we give a brief literature review on the semi-implicit EM method on two aspects: the finite-time convergence and asymptotic behaviours.

For the finite time convergence, Hu studied the semi-implicit EM method for stochastic differential equations with the drift coefficient containing super-linear terms~\cite{Hu1996}. 
Mao and Szpruch further investigated the case that both the drift and the diffusion coefficients may contain super-linear terms~\cite{MaoSzpruch2013}. Liu et al. employed the semi-implicit EM method for stochastic differential delay equations~\cite{LiuCaoFan2004}. Zong et al. studied the stochastic theta methods for some SDDEs~\cite{ZongWuHuang2015}, where the semi-implicit EM method is a special case. When the MS is taken into consideration, Zhou studied the semi-implicit EM method for a class of highly non-linear SDDEs with MS~\cite{Zhou2015}.

For various asymptotic behaviours, the semi-implicit EM method was used to reproduce properties that underlying stochastic equations posses. Considering stabilities about the trivial solution, Higham et al. studied stabilities in small moment sense and almost sure sense of the semi-implicit EM method for some SDEs~\cite{HighamMaoYuan2007}. Wu et al. further studied the almost sure stability of this method for SDDEs~\cite{WuMaoSzpruch2010}. When the MS is taken into account, Rathinasamy and Balachandran proved that the semi-implicit Euler method is mean square stable and general mean square stable for some stochastic differential equations with multiple delays and Markovian switching~\cite{RathinasamyBalachandran2008}. Move to the asymptotic behaviours in the distribution sense, Liu and Mao investigated numerical approximations to invariant measures of a class of SDEs with the drift coefficient containing super-linear term~\cite{LiuMao2015}. Liu et al. further studied the same topic for some SDEs, whose diffusion coefficient may also contain super-linear terms~\cite{LiuMaoWu2023}. Shi et al. studied the numerical invariant measures of the semi-implicit for some stochastic functional differential equations~\cite{ShiWangMaoWu2024}. As the MS came into play, Li et al. proved that the semi-implicit EM method is able to approximate invariant measure of SDEs with MS~\cite{LiMaYangYuan2018}.

Inspired by the enlightening work of Bao et al. \cite{BaoShaoYuan2023}, we will apply the the semi-implicit EM method to a class of SDDEs with MS and investigate invariant measures of numerical solutions generated by this method in this paper. On one hand, our work could be regarded as a non-trivial extension of \cite{LiMaYangYuan2018} to the case of delay equations. On the other hand, our theoretical results in this paper confirm that the semi-implicit EM is a trusted numerical method that can be used in simulations for stochastic control theories like~ \cite{LiLiuLuoMao2022,LiuZhu2026,SongYinShenLi2025,YouHuLuMao2022,YuZhuChen2026}.

Our contribution is twofold.
\begin{itemize}
    \item For the numerical solution generated by the semi-implicit Euler-Maruyama method, the existence and uniqueness of the invariant measure of it is proved.
    \item The convergence of the numerical invariant measure to the underlying one is proved.
\end{itemize}

The rest of the paper is arranged in the following way. The mathematical preliminaries including notations, assumptions and the introduction to the numerical method are put in Section~\ref{sec:preliminaries}. Main theorems and lemmas, as well as their proofs, are presented in Section~\ref{sec:proof}. Numerical examples that are used to illustrate those theoretical results are displayed in Section~\ref{sec:NE}. We conclude this paper and point out some potential doable future works in Section~\ref{sec:CFS}.


\section{Mathematical preliminaries}
\label{sec:preliminaries}

The basic notations, the equation and assumptions on coefficients are put in Section \ref{subsec:NEA}. The semi-implicit Euler–Maruyama method, as well as basic requirement on it, is introduced in Section \ref{subsec:siEM}. The Wasserstein distance and other relevant definitions are put in Section \ref{subsec:Wd}  

\subsection{The equation and assumptions}
\label{subsec:NEA}

Throughout this article, the following notations will be used. 
Let $\mathbb{R}^n$ be the $n$-dimensional Euclidean space and $\mathcal{B}(\mathbb{R}^n) $ be the family of all Borel measurable sets in $\mathbb{R}^n$. $\N$ denotes the set of all non-negative integers.  
For $\tau>0$, $\mathcal{C}_{\tau}:=\mathcal{C}([-\tau,0];\mathbb{R}^n)$ is the family of continuous functions $\xi : [-\tau, 0] \to \mathbb{R}^n $ with norm $\|\xi\|=\sup_{-\tau\le u \le 0}|\xi(u)|$.
For a vector $x$, $|x|$ means its Euclidean norm.
For a matrix $A$, 
$|A|=\sqrt{\text{trace}(A^TA)}$ means its trace norm.
For a symmetric matrix $A$, $\lambda_{\min}(A)$ and $\lambda_{\max}(A)$ are its smallest and largest eigenvalues, respectively. 
$A>0$ ($A<0$) means that $A$ is a positively definite (negatively definite) matrix. 
If both $a$ and $b$ are real numbers, we denote $a\wedge b = \min\{a,b\}$ and $a\vee b = \max\{a,b\}$.
$[x]$ means that the integer part of $x\ge0$.
For a set $A$, define $\mathbf{1}_A(x) = 1$ if $ x \in A$, and $\mathbf{1}_A(x) = 0$ if $ x \notin A$.

Let $(\Omega,\mathcal{F},\{\mathcal{F}_t\}_{t\ge 0},\mathbb{P})$ be a complete probability space.
Let filtration
\[
 \{\mathcal{F}_t\}_{t\ge 0}=\sigma\bigl((B(s),r(s)),\,0\le s\le t\bigr)\vee\mathcal N,
\]
satisfying the usual condition (i.e. it is increasing and right continuous), where $\mathcal N$ denotes the collection of all $\mathbb P$-null sets in $\mathcal F$.
$B(t)$ is an $m$-dimensional Brownian motion defined on this space. 
Also, there is a right continuous irreducible Markov chain $\{r(t)\}_{t \in \mathbb{R}_+}$ on this space taking values in a finite state space $\mathbb{S} = \{1, 2, \cdots,N\}$ with generator $\Gamma=(\gamma_{ij})_{N\times N}$ given by
\begin{equation}\nonumber
    \mathbb{P}\{r(t+\Delta)=j|r(t)=i\}=\left\{
        \begin{array}{rcl}
            {\gamma_{ij}\Delta+o(\Delta)}, & & {i\neq j,}\\
            {1+\gamma_{ii}\Delta+o(\Delta)},  & & {i= j,}
        \end{array}\right.
\end{equation}
where $\Delta>0$, and $\gamma_{ij}>0(i\neq j)$ is the transition rate from state $i$ to $j$ with $\gamma_{ii}=-\sum_{j\neq i}\gamma_{ij}$. 
Assume that $r(t)$ and $B(t)$ are independent. 

In this paper, we focus on the stochastic differential delay equations with a constant delay, given by
\begin{equation}\label{eq:sde}
\dd X(t)=f\bigl(X(t), X(t-\tau), r(t)\bigr)\dd t
+g\bigl(X(t), X(t-\tau), r(t)\bigr)\dd B(t)
\end{equation}
for $t\geq 0$, with the initial condition
\begin{equation}\label{eq:initial}
   \{X(\theta):-\tau \le \theta \le 0\} = \xi \in \mathcal{C}([-\tau,0];\mathbb{R}^n), \quad r(0)=i_0\in\mathbb{S},
\end{equation}
where $f:\mathbb{R}^n\times \mathbb{R}^n\times \mathbb{S}\to \mathbb{R}^n$ and $g:\mathbb{R}^n\times \mathbb{R}^n\times \mathbb{S}\to \mathbb{R}^{n\times m}$ are Borel measurable functions.

We impose the following conditions on the drift and diffusion coefficients.

\begin{assumption}\label{ass:A1}
    Assume that both $f$ and $g$ satisfy the local Lipschitz condition:
    for any integer $d\ge 1$, there is a positive constant $H_d$ such that 
    \begin{align*}
        |f(x,y,i)-f(\bar{x},\bar{y},i)|^2 \vee |g(x,y,i)-g(\bar x,\bar{y},i)|^2\le  H_d(|x-\bar{x}|^2+|y-\bar{y}|^2)
    \end{align*}
    holds for any $(x,\bar{x},y,\bar{y},i)\in \mathbb{R}^n\times\mathbb{R}^n\times\mathbb{R}^n\times\mathbb{R}^n\times\mathbb{S}$ with $|x|\vee|\bar{x}|\vee|y|\vee|\bar{y}|\le d$.
\end{assumption}

\begin{assumption}\label{ass:S}
The drift coefficient can be separated into two parts
\begin{equation}\label{eq:S1}
f(x,y,i)=F(x,i)+D(y,i),
\end{equation}
and there exist constants $\alpha_i\in\R$, $\beta_i>0$ and $L\ge 0$ such that $F$, $D$ and $g$ satisfy 
\begin{align}
\inner{x-\bar{x}}{F(x,i)-F(\bar{x},i)}&\le \alpha_i\abs{x-\bar{x}}^{2},\label{eq:S2}\\
\abs{D(y,i)-D(\bar{y},i)}&\le \beta_i\abs{y-\bar{y}},\label{eq:S3}\\
\abs{g(x,y,i)-g(\bar{x},\bar{y},i)}^{2}&\le L ( \abs{x-\bar{x}}^{2}+ \abs{y-\bar{y}}^{2} ),\label{eq:S4}
\end{align}
for all $x,\bar x,y,\bar y\in\R^n$ and $i\in\mathbb S$. Assume that $ D(0,i)=0$ and set
\begin{align*}
    f_0=\max_{i\in\mathbb{S}}|F(0,i)|,\qquad g_0=\max_{i\in\mathbb{S}}|g(0,0,i)|.
\end{align*}
\end{assumption}

\begin{assumption}\label{ass:A3}
Assume that 
\begin{align*}
    \Psi:=-\diag(2\alpha_1+2\beta_1+4L,\cdots,2\alpha_N+2\beta_N+4L)-\Gamma
\end{align*}
is a nonsingular M-matrix.
\end{assumption}
Setting $(\varphi_1,\cdots, \varphi_N )^T = \Psi^{-1}(1, \cdots , 1)^T$, we have $\varphi_i > 0$ for any $i \in\mathbb{S}$. Now define $\varphi(r(t)) =\varphi_{r(t)}= \varphi_i$, as $r(t) = i \in \mathbb{S}$.

According to Theorem 7.14 in \cite{MaoYuan2006}, we will have following theorem on the existence-and-uniqueness of the solution for equation \eqref{eq:sde}.
\begin{theorem}
    Under Assumption \ref{ass:A1} and \ref{ass:S}, equation \eqref{eq:sde} exists a unique global solution for $t\ge 0$ denoted by $X^{\xi,i_0}(t)$, given any initial data $(\xi, i_0)$.
\end{theorem}
Indeed, the coercivity bound required in the existence criterion follows from \eqref{eq:S1}--\eqref{eq:S4} and Young's inequality,
\begin{align*}
     2\langle x,f(x,y,i)\rangle+|g(x,y,i)|^2
 \le C(1+|x|^2+|y|^2).
\end{align*}

Define the $\mathcal{C}_{\tau}$-valued segment process $X^{\xi,i_0}_t=\{X^{\xi,i_0}(t+u): -\tau\le u\le 0\}$ for $t \ge 0$.
It is clear that $(X_t^{\xi,i_0},r^{i_0}(t))$ forms a $\mathcal{C}_{\tau}\times\mathbb{S}$ valued time homogeneous Markov process(\cite{MaoYuan2006}).
Let $\mathcal{L}\left(X_t^{\xi,i_0},r^{i_0}(t)\right)$ denote the law of $\left(X_t^{\xi,i_0},r^{i_0}(t)\right)$.

\subsection{The semi-implicit Euler-Maruyama method}
\label{subsec:siEM}

Now, we follow the following steps to define the semi-implicit EM method.

{\bf Step 1.} For a given time delay $\tau>0$, set the time step $h=\tau/M$ for some positive integer $M \ge 1$. Here and the rest of the paper, set $t_k = kh$.

{\bf Step 2.}
Let $P(h)=(p_{ij}(h))_{N\times N}=e^{h\Gamma}$.
The discrete Markov chain $\{r_k,\ k=0,1,\ldots\}$ can be
simulated as follows: let $r_0=r(0)=i_0$ and give a random pseudo
number $\varsigma_1$ obeying the uniform $(0,1)$ distribution.
Define
\[
r_1=
\begin{cases}
i_1,
& \text{if } i_1\in\mathbb S-\{N\}
  \text{ such that }
  \displaystyle
  \sum_{j=1}^{i_1-1}p_{i_0j}(h)
  \le \varsigma_1
  < \sum_{j=1}^{i_1}p_{i_0j}(h),\\[1.5em]
N,
& \text{if }
  \displaystyle
  \sum_{j=1}^{N-1}p_{i_0j}(h)
  \le \varsigma_1,
\end{cases}
\]
where $\sum_{j=1}^{0}p_{i_0j}(h)=0$ as usual.
In other words, the probability of state $s$ being chosen
is given by $\mathbb P(r_1=s)=p_{i_0s}(h)$.
Generally, after the computations of $r_0,r_1,\ldots,r_k$,
assume a random pseudo number $\varsigma_{k+1}$ obeying
a uniform $(0,1)$ distribution and define $r_{k+1}$ by
\[
r_{k+1}=
\begin{cases}
i_{k+1},
& \text{if } i_{k+1}\in\mathbb S-\{N\}
  \text{ such that }
  \displaystyle
  \sum_{j=1}^{i_{k+1}-1}p_{r_kj}(h)
  \le \varsigma_{k+1}
  < \sum_{j=1}^{i_{k+1}}p_{r_kj}(h),\\[1.5em]
N,
& \text{if }
  \displaystyle
  \sum_{j=1}^{N-1}p_{r_kj}(h)
  \le \varsigma_{k+1}.
\end{cases}
\]
$r(t)$ is approximation to $\{r(t)\}_{t\geq 0}$, i.e. $r(t_k) \approx r_k$. 

{\bf Step 3.} Set $Y_j= \xi(t_j)$ for $-M \le j \le 0 $ and let $\hat \xi$ be the piecewise linear interpolant of these values. 
In particular, $\hat\xi$ is determined by $\xi$ and $h$, $\|\hat\xi-\hat\eta\|\le\|\xi-\eta\|$.
 For any $k \in \N$, the semi-implicit Euler-Maruyama method is defined as 
\begin{equation}\label{eq:scheme}
Y_{k+1}=Y_k+hF(Y_{k+1},r_k)+hD(Y_{k+1-M},r_k)
+g\bigl(Y_k,Y_{k-M},r_k\bigr)\Delta B_k,
\end{equation}
where $\Delta B_k=B(t_{k+1})-B(t_k)$ is the Brownian increment.

{\bf Step 4.} Define the $\mathcal{C}_{\tau}$-valued random variable 
$Y_{t_k} =\{Y_{t_k}(\theta):-\tau\le\theta\le 0\}$, where
\begin{equation}\label{eq:second-moment-segment}
 Y_{t_k}(\theta)=Y_{k+j}
 +\frac{\theta-jh}{h}(Y_{k+j+1}-Y_{k+j})
\end{equation}
for any $\theta\in[jh,(j+1)h]$ and $-M\le j\le-1$.
Under the step-size condition in Lemma~\ref{lem:well-defined}, 
$(Y_{t_k},r_k)$ forms a $\mathcal{C}_{\tau}\times\mathbb{S}$-valued time-homogeneous Markov process. It will be proved in Lemma~\ref{lem:segment-markov} below.
Let $\mathcal{L}(Y_{t_k}^{\hat\xi,i_0},r_k^{i_0})$ denote the law of $(Y_{t_k}^{\hat\xi,i_0},r_k^{i_0})$.
Let $P_{t_k}^{h}(\hat\xi,i_0;\mathrm d\eta\times\{j\})$
denote the transition probability kernel of the time-homogeneous Markov chain
$\{(Y_{t_k}^{\hat\xi,i_0},r_k^{i_0})\}_{k\ge0}$.
Here $Y_k=Y_{t_k}(0)$ is a node, whereas $Y_{t_k}$ is a segment.
In particular $Y_0=\xi(0)$ and $Y_{t_0}=\hat\xi$.
For $k\ge1$ the kernel on the full space is understood as $P_{t_k}^h(\xi,i;\cdot)=P_{t_k}^h(\hat\xi,i;\cdot)$, with the identity kernel at time zero.

Since the method is an implicit one, we need to make sure that by solving \eqref{eq:scheme} a unique $Y_{k+1}$ should be obtained in each iteration. The next lemma states that the semi-implicit EM method is well defined under some conditions.

\begin{lemma}\label{lem:well-defined}
Let Assumptions~\ref{ass:A1} and \ref{ass:S} hold. If
$$ h\max_{i\in\mathbb S}\alpha_i<1,$$
the semi-implicit EM method \eqref{eq:scheme}
is well defined.
\end{lemma}

\begin{proof}
For each $i\in\mathbb S$, define
$$\Phi_{h,i}(x):=x-hF(x,i).$$
By Assumption~\ref{ass:A1} and \eqref{eq:S1},
$\Phi_{h,i}$ is continuous. Moreover, \eqref{eq:S2} gives
\begin{align*}
    \langle x-y,\Phi_{h,i}(x)-\Phi_{h,i}(y)\rangle
    &=|x-y|^2
      -h\langle x-y,F(x,i)-F(y,i)\rangle\\
    &\ge(1-h\alpha_i)|x-y|^2.
\end{align*}
Thus $\Phi_{h,i}$ is continuous, strongly monotone and bijective (see  \cite[Section~3]{MaoSzpruch2013}).
For $k\ge0$, since $k+1-M\le k$, \eqref{eq:scheme} has the unique solution
$$    Y_{k+1}=\Phi_{h,r_k}^{-1}(Y_k+hD(Y_{k+1-M},r_k)
        +g(Y_k,Y_{k-M},r_k)\Delta B_k).$$
\end{proof}


\subsection{The Wasserstein distance}
\label{subsec:Wd}

We use the metric
\begin{align*}
    d\left( (\xi, i),(\eta, j) \right)= \|\xi-\eta\| +\mathbf{1}_{\{i\neq j\}}
\end{align*}
on $\mathcal{C}_{\tau}\times \mathbb{S}$.
Let $\mathcal{P}(\mathcal{C}_{\tau}\times \mathbb{S})$ be the space of all probability measures on $\mathcal{C}_{\tau}\times \mathbb{S}$ and set
\begin{align*}
    \mathcal{P}_{d,q}(\mathcal{C}_{\tau}\times \mathbb{S}) := \left\{ \mu\in\mathcal{P}(\mathcal{C}_{\tau}\times \mathbb{S})\left| \int_{\mathcal{C}_{\tau}\times \mathbb{S}} d\left((\xi,i),(o,i_0)\right)^q \mu(\dd \xi,i)<\infty \right.\right\},
\end{align*}
where $(o, i_0) \in \mathcal{C}_{\tau}\times \mathbb{S}$ is some fixed point and $q \geq 1$.

  
\begin{definition}\label{def:Wasserstein}
    For $q \ge 1$, define the $q$-Wasserstein distance between  $\mu_1,\mu_2\in\mathcal{P}_{d,q}(\mathcal{C}_{\tau}\times \mathbb{S})$ by
    \begin{align*}
        W_q(\mu_1,\mu_2)&=\left(\inf\limits_{\nu\in C(\mu_1,\mu_2)}\int_{( \mathcal{C}_\tau\times \mathbb{S})\times( \mathcal{C}_\tau\times \mathbb{S})}d\left((\xi,i),(\eta,j) \right)^q \nu\left((\dd \xi,i),(\dd \eta, j)\right)\right)^{\frac{1}{q}},\\
        &=\inf \biggl\{ \bigl[\mathbb{E} {d(X,Y)^q}\bigr]^{\frac{1}{q}}, \quad \text{law}(X)=\mu_1,\quad\text{law} (Y)=\mu_2\biggr\}
    \end{align*}
    where $C(\mu_1,\mu_2)$ denotes the family of all couplings of $\mu_1$ and $\mu_2$, i.e., probability measures $\nu\in C( \cdot\times\cdot)$ whose marginals coincide with $\mu_1$ and $\mu_2$:
    \begin{align*}
        \nu(\cdot,\mathcal{C}_\tau\times \mathbb{S})=\mu_1(\cdot), \qquad \nu(\mathcal{C}_\tau\times \mathbb{S},\cdot)= \mu_2(\cdot).
    \end{align*}
\end{definition}

\begin{definition}\label{def:StableInDistribution}
    For $q \ge 1$, 
    the equation \eqref{eq:sde} is said to be stable in distribution, if there exists a probability measure $\mu_{{\tau}}\in \mathcal{P}_{d,q}(\mathcal{C}_{\tau}\times \mathbb{S})$ such that
    $$
    \lim_{t \to \infty} W_q\left(\mathcal{L}(X_t^{\xi,i_0},r^{i_0}(t)),\mu_{{\tau}}\right)=0
    $$
    holds for any initial data $(\xi,i_0)\in \mathcal{C}_{{\tau}}\times\mathbb{S}$.  
\end{definition}

\begin{definition}\label{def:scheme}
    For $q \ge 1$ and a fixed $h=\tau/M$, 
    the equation \eqref{eq:scheme} is said to be stable in distribution, if there exists a probability measure $\hat\mu_{{Mh}}\in \mathcal{P}_{d,q}(\mathcal{C}_{\tau}\times \mathbb{S})$ such that
    $$
    \lim_{k \to \infty} W_q\left(\mathcal{L}(Y_{t_k}^{\hat\xi,i_0},r_k^{i_0}),\hat\mu_{Mh}\right)=0
    $$
    holds for any initial data $(\xi,i_0)\in \mathcal{C}_{{\tau}}\times\mathbb{S}$.
\end{definition}


In this article, we will employ the Wasserstein distance for our analyses because it enables the simultaneous derivation of exponential convergence rates.

\section{Main Results}
\label{sec:proof}
In Section \ref{subsec:Mthmlem}, the main theorems and their lemmas are presented. Proofs of them are put in the rest subsections.

\subsection{Main theorems and lemmas}
\label{subsec:Mthmlem}

Set
$|\bar{\alpha}|=\max_{i\in\mathbb{S}}|\alpha_{i}|$,  
$\underline{\beta}=\min_{i\in\mathbb{S}}\beta_{i}$,
$\bar{\beta}=\max_{i\in\mathbb{S}}\beta_{i}$,
$\underline{\varphi}=\min_{i\in\mathbb{S}}\varphi_{i}$,
$\bar{\varphi}=\max_{i\in\mathbb{S}}\varphi_{i}$.
Fix $\lambda>0$ with $\lambda\bar\varphi<1$.
Unless otherwise specified, $C$ may change from line to line and is independent of $h,M,k$ and the initial data. 


\begin{lemma}\label{lem:segment-markov}
Suppose that Assumptions~\ref{ass:A1} and \ref{ass:S} hold. If
$$ h\max_{i\in\mathbb S}\alpha_i<1,$$
then $\{(Y_{t_k},r_k)\}_{k\ge0}$ is a time-homogeneous Markov chain
on $\mathcal C_\tau\times\mathbb S$, i.e., 
\begin{align}
 \mathbb P\bigl(&(Y_{t_{k+1}},r_{k+1})\in A\times\{j\}
 \mid (Y_{t_k},r_k)=(\hat\xi,i_0)\bigr)\nonumber\\
 &=\mathbb P\bigl((Y_{t_1},r_1)\in A\times\{j\}
 \mid (Y_{t_0},r_0)=(\hat\xi,i_0)\bigr)
 \label{eq:segment-homogeneous}
\end{align}
and
\begin{align}
 \mathbb P\bigl(&(Y_{t_{k+1}},r_{k+1})\in A\times\{j\}
 \mid\mathcal F_{t_k}\bigr)\nonumber\\
 &=\mathbb P\bigl((Y_{t_{k+1}},r_{k+1})\in A\times\{j\}
 \mid Y_{t_k},r_k\bigr)\quad\text{a.s.,}
 \label{eq:segment-markov}
\end{align}
holds for any $A\in\mathcal B(\mathcal C_\tau)$,
$(\xi,i_0)\in\mathcal C_\tau\times\mathbb S$ and $j\in\mathbb{S}$, where $\hat\xi$ is defined in Step~3.
\end{lemma}

\begin{lemma}\label{lem:uniform-boundedness}
Suppose that Assumptions~\ref{ass:A1}, \ref{ass:S} and \ref{ass:A3} hold.
If 
\begin{align*}
    4(\bar\beta\bar\varphi-\underline\beta\underline\varphi)
    +8L(\bar\varphi-\underline\varphi)\le \lambda\bar\varphi,
\end{align*} 
then there exist constants $\bar h>0$ and $C>0$, such that
\begin{equation}\label{eq:uniform-second-moment-result}
 \mathbb E \|Y_{t_k}^{\hat\xi,i_0}\|^2
 \le C(1+\|\xi\|^2)
\end{equation}
holds for any $(\xi,i_0)\in\mathcal C_\tau\times\mathbb S$, $h=\tau/M\in(0,\bar h)$ and $k\in\mathbb N$,
where $\hat\xi$ is defined in Step~3 and the constants
$\bar h$ and $C$ are independent of $h,M,k,\xi$ and $i_0$.

\end{lemma}

\begin{lemma}\label{lem:asymptotic-attractivity}
Suppose that Assumptions~\ref{ass:A1}, \ref{ass:S} and \ref{ass:A3} hold.
If $$ 4(-\underline\beta\underline\varphi+\bar\beta\bar\varphi)
+8L(-\underline\varphi+\bar\varphi) <\lambda\bar\varphi,$$
then there exist constants $\bar h>0$, $C>0$ and
$\bar\varepsilon>0$, such that 
\begin{equation}\label{eq:L2-result}
 \mathbb E \|Y_{t_k}^{\hat\xi,i_0}-Y_{t_k}^{\hat\eta,i_0}\|^2
 \le Ce^{-\bar\varepsilon t_{k}}\|\xi-\eta\|^2
\end{equation}
holds for any $(\xi,\eta,i_0)\in\mathcal C_\tau\times\mathcal C_\tau\times\mathbb S $, $h=\tau/M\in(0,\bar h)$ and $k\in\mathbb{N}$, 
where $\hat\xi,\hat\eta$ are defined in Step~3 and 
the constant $\bar h, C, \bar\varepsilon$ independent of $h,M,k,\xi,\eta,i_0$.
\end{lemma}

\begin{lemma}\label{lem:attractivity-auxiliary}
Suppose that Assumptions~\ref{ass:A1}, \ref{ass:S} and
\ref{ass:A3} hold. If
\[
 4(\bar\beta\bar\varphi-\underline\beta\underline\varphi)
 +8L(\bar\varphi-\underline\varphi)
 <\lambda\bar\varphi,
\]
then, for any fixed $q\in[1,2)$, there exist constants
$\bar h>0$, $C>0$ and $\zeta>0$, such that
\begin{equation}\label{eq:joint-coupling}
 \E\|Y_{t_k}^{\hat\xi,i_0}
 -Y_{t_k}^{\hat\eta,j_0}\|^q
 \le C(1+\|\xi\|^q+\|\eta\|^q)e^{-\zeta t_k}
\end{equation}
holds for any $(\xi,\eta,i_0,j_0)\in\mathcal C_\tau\times\mathcal C_\tau\times\mathbb S \times\mathbb S$,
$h=\tau/M\in(0,\bar h)$ and $k\in\mathbb{N} $, where $\bar h$, $C$ and $\zeta$ independent of $h,M,k,\xi,\eta,i_0,j_0$.
\end{lemma}

\begin{theorem}\label{thm:main}
Suppose that Assumptions~\ref{ass:A1}, \ref{ass:S} and
\ref{ass:A3} hold. If
\[
 4(\bar\beta\bar\varphi-\underline\beta\underline\varphi)
 +8L(\bar\varphi-\underline\varphi)<\lambda\bar\varphi<1,
\]
then there exists a constant $\bar h>0$, such that the numerical segment process $\{(Y_{t_k},r_k)\}_{k\ge0}$ admits a unique invariant
probability measure
$\hat\mu_{Mh}\in\mathcal P_{d,2}(\mathcal C_\tau\times\mathbb S)$ for any
$h=\tau/M\in(0,\bar h]$.
Moreover, 
\begin{equation}\label{eq:main}
 W_q\left(
 \mathcal L(Y_{t_k}^{\hat\xi,i_0},r_k^{i_0}),
 \hat\mu_{Mh}\right)
 \le C(1+\|\xi\|)e^{-\frac{\zeta}{q}t_k},
 \qquad k\ge0,
\end{equation}
holds for any fixed $q\in[1,2)$ and any initial data $(\xi,i_0)\in\mathcal C_\tau\times\mathbb S$,
where $\zeta$ is given in Lemma~\ref{lem:attractivity-auxiliary}
and $C$ is a positive constant independent of $h,M,k,\xi,\hat\xi,i_0$.
\end{theorem}

\begin{theorem}\label{thm:measure-convergence}
Under the conditions of Theorem~\ref{thm:main}, 
let $\mu_\tau$
denote the unique invariant law of $(X_t,r(t))$ on
$\mathcal C_\tau\times\mathbb S$.
For each fixed $1\le q<2$,
$$\lim_{h\to0}W_q(\mu_\tau,\hat\mu_{Mh})=0,\qquad h=\tau/M.$$

Furthermore, if there exist $c,a>0$ such that
\begin{equation}\label{eq:polynomial-difference}
 |F(x,i)-F(\bar x,i)|^2\le c(1+|x|^a+|\bar x|^a)|x-\bar x|^2,
 \qquad x,\bar x\in\R^n,\ i\in\mathbb S,
\end{equation}
then there exist $\gamma\in(0,1/2)$ and $C>0$, independent of $h$
and $M$, such that
$$W_q(\mu_\tau,\hat\mu_{Mh})\le Ch^\gamma$$
for all sufficiently small $h=\tau/M$.
\end{theorem}

\subsection{The Proof of Lemma \ref{lem:segment-markov}}
\begin{proof}
Following \cite[Lemma~5.1]{BaoShaoYuan2023}, we first prove
\eqref{eq:segment-homogeneous}. 
By \eqref{eq:second-moment-segment}, $Y_{t_k}(\ell h)=Y_{k+\ell}$ for $-M\le\ell\le0$,
It follows from \eqref{eq:scheme} and Lemma~\ref{lem:well-defined} that
\begin{align}
 Y_{t_1}(\theta)
 &=Y_{1+\ell}+\frac{\theta-\ell h}{h}
 (Y_{2+\ell}-Y_{1+\ell})\nonumber\\
 &=
 \begin{cases}
 Y_{t_0}(0)+\dfrac{\theta+h}{h}
 \bigl(Y_1-Y_{t_0}(0)\bigr),
 &\theta\in[-h,0],\\[6pt]
 Y_{t_0}((1+\ell)h)
 +\dfrac{\theta-\ell h}{h}
 \bigl(Y_{t_0}((2+\ell)h)-Y_{t_0}((1+\ell)h)\bigr),
 &\ell\ne-1,
 \end{cases}
 \label{eq:first-segment}
\end{align}
where
\begin{align*}
 Y_1
 =\Phi_{h,r_0}^{-1}\Big(
 Y_{t_0}(0)+hD(Y_{t_0}(h-\tau),r_0)
 +g(Y_{t_0}(0),Y_{t_0}(-\tau),r_0)\Delta B_0
 \Big).
\end{align*}
Similarly,
\begin{align}
 Y_{t_{k+1}}(\theta)
 &=Y_{k+1+\ell}+\frac{\theta-\ell h}{h}
 (Y_{k+2+\ell}-Y_{k+1+\ell})\nonumber\\
 &=
 \begin{cases}
 Y_{t_k}(0)+\dfrac{\theta+h}{h}
 \bigl(Y_{k+1}-Y_{t_k}(0)\bigr),
 &\theta\in[-h,0],\\[6pt]
 Y_{t_k}((1+\ell)h)
 +\dfrac{\theta-\ell h}{h}
 \bigl(Y_{t_k}((2+\ell)h)-Y_{t_k}((1+\ell)h)\bigr),
 &\ell\ne-1,
 \end{cases}
 \label{eq:next-segment}
\end{align}
where
\begin{align*}
 Y_{k+1}
 =\Phi_{h,r_k}^{-1}\Big(
 Y_{t_k}(0)+hD(Y_{t_k}(h-\tau),r_k)
 +g(Y_{t_k}(0),Y_{t_k}(-\tau),r_k)\Delta B_k
 \Big).
\end{align*}
Here $\theta\in[\ell h,(\ell+1)h]$ and
$\ell=-M,\ldots,-1$.
The inverse $\Phi_{h,i}^{-1}$ is continuous, and $\Delta B_k$ is independent of $\mathcal F_{t_k}\vee\sigma(r_{k+1})$.
Hence the new segment and $r_{k+1}$ are conditionally independent
given $\mathcal F_{t_k}$.


Comparing \eqref{eq:first-segment} with \eqref{eq:next-segment}
and noting that
\[
 \Delta B_k\overset{d}{=}\Delta B_0,\qquad
 \mathbb P(r_{k+1}=j\mid r_k=i)
 =p_{ij}(h)
 =\mathbb P(r_1=j\mid r_0=i),
\]
we obtain
\begin{align*}
 \mathbb P\bigl((Y_{t_{k+1}},r_{k+1})\in A\times\{j\}
 \mid(Y_{t_k},r_k)=(\hat\xi,i)\bigr)
 &=\mathbb P(Y_{t_1}^{\hat\xi,i}\in A)p_{ij}(h)\\
 &=\mathbb P\bigl((Y_{t_1},r_1)\in A\times\{j\}
 \mid(Y_{t_0},r_0)=(\hat\xi,i)\bigr).
\end{align*}
Thus \eqref{eq:segment-homogeneous} holds.

Next, we verify \eqref{eq:segment-markov}.
By \eqref{eq:next-segment}, $Y_{t_{k+1}}$ is a measurable
function of $(Y_{t_k},r_k,\Delta B_k)$. Since $\Delta B_k$
is independent of $\mathcal F_{t_k}\vee\sigma(r_{k+1})$,
we have
\begin{align*}
 \mathbb P\bigl((Y_{t_{k+1}},r_{k+1})\in A\times\{j\}
 \mid\mathcal F_{t_k}\bigr)
 &=\E\bigl(
 \mathbf1_{A\times\{j\}}(Y_{t_{k+1}},r_{k+1})
 \mid\mathcal F_{t_k}\bigr)\\
 &=\E\bigl(\mathbf1_A(Y_{t_{k+1}})
 \mid\mathcal F_{t_k}\bigr)
 \E\bigl(\mathbf1_{\{j\}}(r_{k+1})
 \mid\mathcal F_{t_k}\bigr)\\
 &=\left.
 \E\bigl(\mathbf1_A(Y_{t_1}^{\hat\xi,i})\bigr)
 \right|_{(\hat\xi,i)=(Y_{t_k},r_k)}
 \left.\E\bigl(\mathbf1_{\{j\}}(r_1^i)\bigr)
 \right|_{i=r_k}\\
 &=\left.
 \mathbb P(Y_{t_1}^{\hat\xi,i}\in A)
 \mathbb P(r_1^i=j)
 \right|_{(\hat\xi,i)=(Y_{t_k},r_k)}\\
 &=\left.
 \mathbb P\bigl((Y_{t_1}^{\hat\xi,i},r_1^i)
 \in A\times\{j\}\bigr)
 \right|_{(\hat\xi,i)=(Y_{t_k},r_k)}\\
 &=\mathbb P\bigl((Y_{t_{k+1}},r_{k+1})
 \in A\times\{j\}\mid Y_{t_k},r_k\bigr).
\end{align*}
Hence \eqref{eq:segment-markov} holds. Consequently,
$\{(Y_{t_k},r_k)\}_{k\ge0}$ is a time-homogeneous Markov chain.

\end{proof}

\subsection{The Proof of Lemma \ref{lem:uniform-boundedness}}
\begin{proof}
For brevity, we suppress the superscripts $\hat\xi$ and $i_0$ on
the numerical solution.
Recall the constants $f_0,g_0$ in Assumption~\ref{ass:S}.

Since $D(0,i)=0$, Assumption~\ref{ass:S} and Young's inequality give,
for every $i\in\mathbb S$,
\begin{align*}
    \inner{x}{F(x,i)}\le &\Bigl(\alpha_i+\frac{\lambda}{16}\Bigr)|x|^2+\frac{4}{\lambda}f_0^2,\\
    |D(y,i)|\le&\beta_i|y|.
\end{align*}
Recall that the numerical scheme is given by 
$$Y_{k+1}=Y_k+hF(Y_{k+1},r_k)+hD(Y_{k+1-M},r_k)+g(Y_{k},Y_{k-M},r_k)\Delta B_k.$$
Taking the inner product of both sides with $Y_{k+1}$ and applying
the preceding bounds and Young's inequality, we obtain
\begin{align*}
    |Y_{k+1}|^2=&\inner{Y_{k+1}}{hF(Y_{k+1},r_k)}+\inner{Y_{k+1}}{hD(Y_{k+1-M},r_k)}+\inner{Y_{k+1}}{Y_k+g(Y_{k},Y_{k-M},r_k)\Delta B_k}\\
    \le & (\alpha_{r_k}+\frac{\lambda}{16})h|Y_{k+1}|^2
    +\frac{4}{\lambda}hf_0^2
    +\frac{1}{2}\beta_{r_k}h|Y_{k+1}|^2 
    +\frac{1}{2}\beta_{r_k}h|Y_{k+1-M}|^2
    +\frac{1}{2}|Y_{k+1}|^2\\
    &+\frac{1}{2}|Y_k+g(Y_{k},Y_{k-M},r_k)\Delta B_k|^2.
\end{align*}
Choose $\hat h_1 \in (0, 1]$ such that 
\begin{align*}
    \left(2|\bar{\alpha}|+\bar{\beta} +\frac{\lambda}{8}\right)\hat h_1
\le\frac{1}{2}.
\end{align*} 
Then for any $h\in(0,\hat h_1)$
\begin{align*}
    |Y_{k+1}|^2
    \le & \frac{1}{1-(2\alpha_{r_k}+\beta_{r_k}+\frac{\lambda}{8})h}\Bigl(|Y_k+g(Y_{k},Y_{k-M},r_k)\Delta B_k|^2
    +\beta_{r_k}h|Y_{k+1-M}|^2
    +\frac{8}{\lambda}hf_0^2
    \Bigr).
\end{align*}

Taking conditional expectations given $\mathcal F_{t_k}$, we obtain
\begin{align}\label{eq:usm-resolvent}
    \E\bigl(|Y_{k+1}|^2 \mid \mathcal{F}_{t_k}\bigr)
    \le & \frac{1}{1-(2\alpha_{r_k}+\beta_{r_k}+\frac{\lambda}{8})h}\E\Bigl(|Y_k+g(Y_{k},Y_{k-M},r_k)\Delta B_k|^2\nonumber\\
    &+\beta_{r_k}h|Y_{k+1-M}|^2
    +\frac{8}{\lambda}hf_0^2 \mid \mathcal{F}_{t_k}\Bigr) .
\end{align}
Since $\Delta B_k$ is independent of $\mathcal{F}_{t_k}$, we have
$$\mathbb{E}\bigl(\Delta B_k \mid \mathcal{F}_{t_k}\bigr)=0,\qquad \mathbb{E}\bigr(|A\Delta B_k|^2 \mid \mathcal{F}_{t_k}\bigr)=|A|^2h$$
for every $\mathcal F_{t_k}$-measurable $n\times m$ matrix $A$. 
Hence, by Assumption~\ref{ass:S},
\begin{align*}
    \E\Bigl(&|Y_k+g(Y_{k},Y_{k-M},r_k)\Delta B_k|^2\mid \mathcal{F}_{t_k}\Bigr) \\
    &=\E\Bigl(|Y_k|^2+|g(Y_{k},Y_{k-M},r_k)\Delta B_k|^2+2Y_k^Tg(Y_k,Y_{k-M},r_k)\Delta B_k\mid \mathcal{F}_{t_k}\Bigr)\\ 
    &\le (1+2Lh)|Y_k|^2+2Lh|Y_{k-M}|^2+2hg_0^2 .
\end{align*}
Then \eqref{eq:usm-resolvent} implies
\begin{align*}
    \E\bigl(|Y_{k+1}|^2 \mid \mathcal{F}_{t_k}\bigr)
    \le & \frac{1}{1-(2\alpha_{r_k}+\beta_{r_k}+\frac{\lambda}{8})h}
    \Bigl((1+2Lh)|Y_k|^2
    +\beta_{r_k}h|Y_{k+1-M}|^2\\
    &+2Lh|Y_{k-M}|^2
    +\frac{8}{\lambda}hf_0^2+2hg_0^2 \Bigr) .
\end{align*}
For $i\in\mathbb S$ and $0\le u\le\hat h_1$, define
$$
U_i(u)=\left[1-\left(2\alpha_{i}+\beta_{i}+\frac{\lambda}{8}\right) u \right]^{-1}.
$$
Then
\begin{align*}
    U_i'(0)=2\alpha_{i}+\beta_{i}+\frac{\lambda}{8},\qquad
U_i''(u)
=2\left(2\alpha_{i}+\beta_{i}+\frac{\lambda}{8}\right)^2
\left[1-\left(2\alpha_{i}+\beta_{i}+\frac{\lambda}{8}\right)u\right]^{-3}.
\end{align*}
By Taylor's theorem, for some $\vartheta\in(0,1)$,
\begin{align*}
    U_i(u)= U_i(0)+U_i'(0)u+\frac12U_i''(\vartheta u)u^2,
\qquad \vartheta\in(0,1).
\end{align*}
Choose $\hat h_2 \in (0, \hat h_1]$ such that
\begin{align*}
    8\left(2|\bar{\alpha}|+\bar{\beta} +\frac{\lambda}{8}\right)^2 \hat h_2 \le \frac{\lambda}{16},
\end{align*}
this yields that for any $h\in(0, \hat h_2)$,
\begin{align*}
    \frac{1}{1-\left(2\alpha_{r_k}+\beta_{r_k}+\frac{\lambda}{8}\right)h}
    \le & 1+\left(2\alpha_{r_k}+\beta_{r_k}+\frac{\lambda}{8}\right)h
    +\frac{\left(2|\bar{\alpha}|+\bar{\beta} +\frac{\lambda}{8}\right)^2h^2}
    {\left[1-\left(2|\bar{\alpha}|+\bar{\beta}+\frac{\lambda}{8}\right)\hat h_2\right]^3
    }\\
    \le & 1+\left(2\alpha_{r_k}+\beta_{r_k}+\frac{\lambda}{8}\right)h
    +\left(1-\frac{1}{2}\right)^{-3}{\left(2|\bar{\alpha}|+\bar{\beta} +\frac{\lambda}{8}\right)^2h^2}\\
    \le & 1+\left(2\alpha_{r_k}+\beta_{r_k}+\frac{3\lambda}{16}\right)h.
\end{align*}
Then \eqref{eq:usm-resolvent} implies
\begin{align*}
    \E\bigl(|Y_{k+1}|^2 \mid \mathcal{F}_{t_k}\bigr)
    \le & \left(1+\Bigl(2\alpha_{r_k}+\beta_{r_k}+\frac{3\lambda}{16}\Bigr)h\right)
    \biggl( (1+2Lh)|Y_k|^2
    +\beta_{r_k}h |Y_{k+1-M}|^2\\
    & +2Lh |Y_{k-M}|^2
    +\frac{8}{\lambda}hf_0^2+2hg_0^2 
    \biggr) .
\end{align*}
Choose $\hat h_3 \in (0, \hat h_2]$ such that 
\begin{align*}
    & \Bigl(2|\bar{\alpha}|+\bar{\beta} +\frac{3\lambda}{16}\Bigr)2L\hat h_3\le \frac{\lambda}{16},\\
        & \Bigl(2|\bar{\alpha}|+\bar{\beta} +\frac{3\lambda}{16}\Bigr)\bar\beta\hat h_3\le \frac{\lambda}{16},\\
            & \Bigl(2|\bar{\alpha}|+\bar{\beta} +\frac{3\lambda}{16}\bigr)\hat h_3\le 1.
\end{align*}
It follows that for $h\in(0,\hat h_3)$,
\begin{align*}
    \E\bigl(|Y_{k+1}|^2 \mid \mathcal{F}_{t_k}\bigr)
    \le &\left(1+\Bigl(2\alpha_{r_k}+\beta_{r_k}+2L+\frac{\lambda}{4}\Bigr)h \right)|Y_k|^2
    +\Bigl(\beta_{r_k}+\frac{\lambda}{16}\Bigr)h |Y_{k+1-M}|^2\\
    & +\Bigl(2L+\frac{\lambda}{16}\Bigr)h |Y_{k-M}|^2
    +\Bigl(\frac{16}{\lambda}f_0^2+4g_0^2\Bigr)h.
\end{align*}

Next, we consider the Lyapunov equation $V(x,i)=\varphi_i|x|^2$. 
If $r_{k}=i$, the Markov property gives $\mathbb P(r_{k+1}=j\mid\mathcal F_{t_k})=p_{ij}(h)$.
Since 
\begin{align*}
    &\varphi_{r_{k+1}}=\sum_{j=1}^{N}\varphi_j\mathbf1_{\{r_{k+1}=j\}},\quad (\Gamma\varphi)_i=\sum\limits_{j=1}^{N}\varphi_j\gamma_{ij},\quad \\
&\left|\frac{\dd^2}{\dd u^2}(e^{u\Gamma}\varphi)_i\right|
 =|(e^{u\Gamma}\Gamma^2\varphi)_i|
 \le\max_{j\in\mathbb{S}}|(\Gamma^2\varphi)_j|.
\end{align*}
Taylor's theorem gives
\begin{align*}
\mathbb E\bigl(\varphi_{r_{k+1}}\mid\mathcal F_{t_k}\bigr)
=&\sum_{j=1}^{N}\varphi_j
  \mathbb P\bigl(r_{k+1}=j\mid\mathcal F_{t_k}\bigr)
=\sum_{j=1}^{N}\varphi_jp_{r_kj}(h)
=(e^{h\Gamma}\varphi)_{r_k}\\
\le & \varphi_{r_k}+(\Gamma\varphi)_{r_k}h+\frac{1}{2}\max_{j\in\mathbb{S}}|(\Gamma^2\varphi)_j|h^2.
\end{align*}
Choose $\hat h_4\in(0,\hat h_3]$ such that 
\begin{align*}
    & \max_{j\in\mathbb{S}}|(\Gamma^2\varphi)_j|\hat h_4\le \frac{\lambda}{8}\underline\varphi.
\end{align*}
Then, for any $h\in(0,\hat h_4)$,
\begin{align*}
\mathbb E\bigl(\varphi_{r_{k+1}}\mid\mathcal F_{t_k}\bigr)
\le \varphi_{r_k}+(\Gamma\varphi)_{r_k}h+\frac{\lambda}{16}\varphi_{r_k}h.
\end{align*}
Then by By the conditional independence established in the proof of
Lemma~\ref{lem:segment-markov},
\begin{align*}
\mathbb E\bigl(
\varphi_{r_{k+1}}|Y_{k+1}|^2\mid\mathcal F_{t_k}
\bigr)
= & \mathbb E\Bigl( \mathbb E\bigl(\varphi_{r_{k+1}}\mid\mathcal F_{t_k}\bigr)\ 
|Y_{k+1}|^2\mid\mathcal F_{t_k}\Bigr)
=\sum_{j=1}^{N}\varphi_jp_{r_kj}(h)
\mathbb E\Bigl(|Y_{k+1}|^2\mid\mathcal F_{t_k}\Bigr)\\
 \le &\Bigl(\varphi_{r_k}+(\Gamma\varphi)_{r_k}h+\frac{\lambda}{16}\varphi_{r_k}h\Bigr)\mathbb E\Bigl(|Y_{k+1}|^2\mid\mathcal F_{t_k}\Bigr)  .
 \end{align*}
Combining this inequality with \eqref{eq:usm-resolvent}  and taking expectations, we obtain 
\begin{align*}
  \E\bigl(\varphi_{r_{k+1}}|Y_{k+1}|^2\bigr)
= & \E\Bigl(\mathbb E\bigl(\varphi_{r_{k+1}}|Y_{k+1}|^2\mid\mathcal F_{t_k}\bigr)\Bigr)\\
\le & \E\bigl(J_1|Y_k|^2\bigr)
    + \E \bigl(J_2|Y_{k+1-M}|^2\bigr)
    + \E \bigl(J_3 |Y_{k-M}|^2\bigr)
    + \E J_4,
\end{align*}
where
\begin{align*}
    J_1= & \Bigl(\varphi_{r_k}+(\Gamma\varphi)_{r_k}h+\frac{\lambda}{16}h\varphi_{r_k}\Bigr)
    \left(1+\Bigl(2\alpha_{r_k}+\beta_{r_k}+2L+\frac{\lambda}{4}\Bigr)h \right),\\
    J_2= & \Bigl(\varphi_{r_k}+(\Gamma\varphi)_{r_k}h+\frac{\lambda}{16}h\varphi_{r_k}\Bigr)\Bigl(\beta_{r_k}+\frac{\lambda}{16}\Bigr)h,\\
    J_3= & \Bigl(\varphi_{r_k}+(\Gamma\varphi)_{r_k}h+\frac{\lambda}{16}h\varphi_{r_k}\Bigr)\Bigl(2L+\frac{\lambda}{16}\Bigr)h, \\
    J_4= & \Bigl(\varphi_{r_k}+(\Gamma\varphi)_{r_k}h+\frac{\lambda}{16}h\varphi_{r_k}\Bigr)\Bigl(\frac{16}{\lambda}f_0^2+4g_0^2\Bigr)h.
\end{align*}
Choose $\bar h\in(0,\hat h_4]$ sufficiently small that
\begin{align*}
    & \max_{i\in\mathbb{S}}\biggl|\frac{(\Gamma\varphi)_{i}}{\varphi_{i}}+\frac{\lambda}{16}\biggr| \Bigl(2|\bar\alpha|+\bar\beta+2L+\frac{\lambda}{4}\Bigr)\bar h<\frac{\lambda}{16},\\
    & \max_{i\in\mathbb{S}}\biggl|\frac{(\Gamma\varphi)_{i}}{\varphi_{i}}+\frac{\lambda}{16}\biggr| (\bar\beta+\frac{\lambda}{16})\bar h<\frac{\lambda}{16},\\
    & \max_{i\in\mathbb{S}}\biggl|\frac{(\Gamma\varphi)_{i}}{\varphi_{i}}+\frac{\lambda}{16}\biggr| (2L+\frac{\lambda}{16})\bar h<\frac{\lambda}{16},\\
    & \max_{i\in\mathbb{S}}\biggl|\frac{(\Gamma\varphi)_{i}}{\varphi_{i}}+\frac{\lambda}{16}\biggr| \bar h<1.
\end{align*}
By Assumption~\ref{ass:A3}, $\Psi\varphi=\mathbf 1$ gives
$$
 (\Gamma\varphi)_i+(2\alpha_i+2\beta_i+4L)\varphi_i=-1,
 \qquad i\in\mathbb S .
$$
For any $h\in(0,\bar h)$ we have
 \begin{align*}
    J_1 = & \varphi_{r_k}
    +\Bigl((\Gamma\varphi)_{r_k} +\bigl(2\alpha_{r_k}+\beta_{r_k}+2L+\frac{5\lambda}{16}\bigr) \varphi_{r_k} \Bigr) h\\
    & +\Bigl((\Gamma\varphi)_{r_k}+\frac{\lambda}{16}\varphi_{r_k}\Bigr) \Bigl(2\alpha_{r_k}+\beta_{r_k}+2L+\frac{\lambda}{4}\Bigr)h^2\\
    \le & \varphi_{r_k}+\Bigl((\Gamma\varphi)_{r_k}+\bigl(2\alpha_{r_k}+2\beta_{r_k}+4L\bigr)\varphi_{r_k}+\bigl(\frac{3\lambda}{8}-\beta_{r_k}-2L\bigr)\varphi_{r_k}\Bigr)h\\
    \le & \varphi_{r_k} 
    +\Bigl(-1+\frac{3\lambda}{8}\bar\varphi -(\underline\beta +2L)\underline\varphi \Bigr)h,\\
    J_2 \le & (\beta_{r_k}+\frac{\lambda}{8})\varphi_{r_k}h
    \le \Bigl(\bar\beta +\frac{\lambda}{8} \Bigr)\bar\varphi h,\\
    J_3 \le &  (2L+\frac{\lambda}{8})\varphi_{r_k}h 
    \le \Bigr(2L +\frac{\lambda}{8}  \Bigr)\bar\varphi h, \\
    J_4 \le & \Bigl(\frac{32}{\lambda}f_0^2+8g_0^2\Bigr)\bar\varphi h :=C_1h.
 \end{align*}
Consequently,
\begin{align*}
    \mathbb E\bigl( \varphi_{r_{k+1}}|Y_{k+1}|^2
    \bigr)
\le & \mathbb E\bigl( \varphi_{r_{k}}|Y_{k}|^2
    \bigr)
    +\Bigl(-1+\frac{3\lambda}{8}\bar\varphi -(\underline\beta +2L)\underline\varphi \Bigr)h\E|Y_k|^2\\
    & +\Bigl(\bar\beta +\frac{\lambda}{8}\Bigr)\bar\varphi h\E|Y_{k+1-M}|^2
    +\Bigr(2L+\frac{\lambda}{8}\Bigr)\bar\varphi h \E|Y_{k-M}|^2
    +C_1h
\end{align*}

For any $\varepsilon>0$, we have
$$
1-e^{-\varepsilon h}\le\varepsilon h,
\qquad
\mathbb E\bigl(\varphi_{r_k}|Y_k|^2\bigr)
\le\bar\varphi\mathbb E|Y_k|^2.
$$
It follows that
\begin{align}\label{eq:eEvarphiYY}
     e^{\varepsilon t_{k+1}}&\mathbb E\bigl(\varphi_{r_{k+1}}|Y_{k+1}|^2\bigr)
    -e^{\varepsilon t_k} \mathbb E\bigl(\varphi_{r_k}|Y_k|^2\bigr)\nonumber\\
  = & e^{\varepsilon t_{k+1}}
    \Bigl(\mathbb E\bigl(\varphi_{r_{k+1}}|Y_{k+1}|^2\bigr)
    -\mathbb E\bigl(\varphi_{r_k}|Y_k|^2\bigr)\Bigr)
    +e^{\varepsilon t_{k+1}} \bigl(1-e^{-\varepsilon h}\bigr) \mathbb E\bigl(\varphi_{r_k}|Y_k|^2\bigr)\nonumber\\
\le & e^{\varepsilon t_{k+1}}\Bigl(-1+\frac{3\lambda}{8}\bar\varphi-(\underline\beta +2L)\underline\varphi +\varepsilon \bar\varphi\Bigr)h\E|Y_k|^2\nonumber
    +e^{\varepsilon t_{k+1}}\Bigl(\bar\beta +\frac{\lambda}{8} \Bigr)\bar\varphi h\E|Y_{k+1-M}|^2\\
    & +e^{\varepsilon t_{k+1}}\Bigr(2L +\frac{\lambda}{8}  \Bigr)\bar\varphi h \E|Y_{k-M}|^2
    +e^{\varepsilon t_{k+1}}C_1h
\end{align}
Replacing $k$ by $j$ in \eqref{eq:eEvarphiYY} and summing from $j=0$ to $k$, we obtain
\begin{align}\label{eq:eEvarphiY}
    e^{\varepsilon t_{k+1}}\mathbb E\bigl(\varphi_{r_{k+1}}|Y_{k+1}|^2\bigr) \nonumber
\le & \mathbb E\bigl(\varphi_{r_0}|Y_0|^2\bigr) +\Bigl(-1 +\frac{3\lambda}{8}\bar\varphi -(\underline\beta +2L)\underline\varphi +\varepsilon \bar\varphi \Bigr) h 
    \sum_{j=0}^{k}e^{\varepsilon t_{j+1}}\E|Y_j|^2\nonumber\\
    & +\Bigl(\bar\beta +\frac{\lambda}{8} \Bigr)\bar\varphi h
    \sum_{j=0}^{k}e^{\varepsilon t_{j+1}}\E|Y_{j+1-M}|^2
    +\Bigr(2L +\frac{\lambda}{8}  \Bigr)\bar\varphi h 
    \sum_{j=0}^{k}e^{\varepsilon t_{j+1}}\E|Y_{j-M}|^2\nonumber\\
    & +\sum_{j=0}^{k}e^{\varepsilon t_{j+1}}C_1h
\end{align}
Note that 
\begin{align*}
    \sum_{j=0}^{k}e^{\varepsilon t_{j+1}}\E|Y_{j+1-M}|^2
    = & e^{\varepsilon (M-1)h}\sum_{j=1-M}^{k+1-M}e^{\varepsilon t_{j+1}}\E|Y_{j}|^2\\
    \le &e^{\varepsilon (M-1)h}\sum_{j=0}^{k}e^{\varepsilon t_{j+1}}\E|Y_{j}|^2
    +e^{\varepsilon (M-1)h}\sum_{j=1-M}^{-1}\E|Y_{j}|^2.
\end{align*}
Similarly,
\begin{align*}
 \sum_{j=0}^k e^{\varepsilon t_{j+1}}\mathbb E|Y_{j-M}|^2
 &=e^{\varepsilon Mh}\sum_{j=-M}^{k-M}e^{\varepsilon t_{j+1}}\mathbb E|Y_j|^2\\
 &\le e^{\varepsilon Mh}\sum_{j=0}^k e^{\varepsilon t_{j+1}}\mathbb E|Y_j|^2
     +e^{\varepsilon Mh}\sum_{j=-M}^{-1}\mathbb E|Y_j|^2 .
\end{align*}
Substituting these two bounds into \eqref{eq:eEvarphiY} gives
\begin{align*}
    e^{\varepsilon t_{k+1}}\mathbb E\bigl(\varphi_{r_{k+1}}|Y_{k+1}|^2\bigr) 
\le & J_5(\varepsilon) h 
    \sum_{j=0}^{k}e^{\varepsilon t_{j+1}}\E|Y_j|^2
     +e^{\varepsilon (M-1)h}\Bigl(\bar\beta +\frac{\lambda}{8} \Bigr)\bar\varphi h
    \sum_{j=1-M}^{-1}\E|Y_{j}|^2\\
    &+e^{\varepsilon Mh}\Bigr(2L +\frac{\lambda}{8}  \Bigr)\bar\varphi h 
    \sum_{j=-M}^{-1}\E|Y_{j}|^2
    +C_1h\sum_{j=0}^{k}e^{\varepsilon t_{j+1}}
    +\mathbb E\bigl(\varphi_{r_0}|Y_0|^2\bigr),
\end{align*}
where, since $Mh=\tau$,
\begin{align*}
    J_5(\varepsilon)=&-1 +\frac{3\lambda}{8}\bar\varphi -(\underline\beta+2L)\underline\varphi +\varepsilon \bar\varphi 
+e^{\varepsilon (M-1)h}\Bigl(\bar\beta +\frac{\lambda}{8} \Bigr)\bar\varphi
+e^{\varepsilon Mh}\Bigr(2L +\frac{\lambda}{8}  \Bigr)\bar\varphi\\
\le & -1 +\frac{3\lambda}{8}\bar\varphi -(\underline\beta+2L)\underline\varphi +\varepsilon \bar\varphi 
+e^{\varepsilon \tau}\Bigl(\bar\beta +2L+\frac{\lambda}{4} \Bigr)\bar\varphi:=J_6(\varepsilon)
\end{align*}
By the hypothesis of the lemma and the choice of $\lambda$, 
\begin{align*}
    4(-\underline\beta\underline\varphi+\bar\beta\bar\varphi)
+8L(-\underline\varphi+\bar\varphi)\le \lambda\bar\varphi< 1,
\end{align*} 
Hence,
\begin{align*}
    &J_6(0)= -1 +\frac{5\lambda}{8}\bar\varphi+(-\underline\beta\underline\varphi+\bar\beta\bar\varphi)
+2L(-\underline\varphi+\bar\varphi) \le -1 +\frac{7\lambda}{8}\bar\varphi.\\
&\lim_{\varepsilon\to\infty}J_6(\varepsilon)=\infty.
\end{align*}
Since $J_6$ is continuous at zero and independent of $h$ and $M$,
we can choose $\bar\varepsilon>0$, independently of $h$ and $M$,
such that
\begin{align*}
    J_5(\bar\varepsilon)\le J_6(\bar\varepsilon)\le &-1 +\frac{15\lambda}{16}\bar\varphi < 0.
\end{align*}
Using $|Y_j|\le\|\hat\xi\|$ for $-M\le j\le0$ and $Mh=\tau$,
we therefore obtain
\begin{align}\label{eq:segment-nodal-bound}
    e^{\bar\varepsilon t_{k+1}}\mathbb E\bigl(\varphi_{r_{k+1}}|Y_{k+1}|^2\bigr) 
\le &
    \biggl[
\bar\varphi+
\tau e^{\bar\varepsilon\tau}
\Bigl(\bar\beta+2L+\frac{\lambda}{4}\Bigr)\bar\varphi\biggr]\|\hat\xi\|^2
    +C_1h\sum_{j=0}^{k}e^{\bar\varepsilon t_{j+1}}.
\end{align}
Since $h\sum_{j=0}^ke^{-\bar\varepsilon jh}
 \le h/(1-e^{-\bar\varepsilon h})
 \le e^{\bar\varepsilon\bar h}/\bar\varepsilon$, we have
\begin{align*}
    \mathbb E|Y_{k+1}|^2
\le & C_2(1+\|\hat\xi\|^2),
\end{align*}
where 
$$C_2=\frac{1}{\underline\varphi}\max\left\{ \bar\varphi
+\tau e^{\bar\varepsilon\tau} \Bigl(\bar\beta+2L+\frac{\lambda}{4}\Bigr) \bar\varphi,\frac{e^{\bar\varepsilon \bar h}C_1}{\bar\varepsilon}
\right\}.$$
Since $\hat\xi$ is the piecewise linear interpolant of $\xi$ on the
initial grid, $\|\hat\xi\|\le\|\xi\|$. Including the initial nodes,
we thus have $\mathbb E|Y_j|^2\le C_2(1+\|\xi\|^2)$ for all $j\ge-M$.

We next estimate the second moment of the segment. In what follows,
$C$ denotes a positive constant that may change from line to line
but is independent of $h$, $M$, $k$, $\xi$, and $i_0$.
Assumption~\ref{ass:S} gives
\begin{equation}\label{eq:segment-diffusion-growth}
    |g(x,y,i)|^2
    \le 2L(|x|^2+|y|^2)+2g_0^2,
\end{equation}
and, by Young's inequality,
\begin{equation}\label{eq:segment-drift-bound}
    2\langle x,F(x,i)+D(y,i)\rangle
    \le C(1+|x|^2+|y|^2).
\end{equation}
Fix $k\ge0$ and set $a=(k-M)\vee0$. Then
$(k-a)h\le\tau$.
For $a\le j<k$, the numerical scheme gives
\begin{align*}
    |Y_{j+1}|^2-|Y_j|^2
    ={}&
    2\langle Y_{j+1},Y_{j+1}-Y_j\rangle
    -|Y_{j+1}-Y_j|^2
    \\
    ={}&
    2h\langle Y_{j+1},
       F(Y_{j+1},r_j)+D(Y_{j+1-M},r_j)\rangle
    \\
    &+2Y_j^Tg(Y_j,Y_{j-M},r_j)\Delta B_j
    \\
    &+2\langle Y_{j+1}-Y_j,
       g(Y_j,Y_{j-M},r_j)\Delta B_j\rangle
       -|Y_{j+1}-Y_j|^2
    \\
    \le{}&
    Ch(1+|Y_{j+1}|^2+|Y_{j+1-M}|^2)
    \\
    &+|g(Y_j,Y_{j-M},r_j)\Delta B_j|^2
    +2Y_j^Tg(Y_j,Y_{j-M},r_j)\Delta B_j.
\end{align*}
Summing from $j=a \to \ell-1$, taking the maximum over
$a\le\ell\le k$, and then taking expectations yield
\begin{align}
    \mathbb E\max_{a\le\ell\le k}|Y_\ell|^2
    \le{}&
    \mathbb E|Y_a|^2
    +Ch\sum_{j=a}^{k-1}
       \bigl(1+\mathbb E|Y_{j+1}|^2
               +\mathbb E|Y_{j+1-M}|^2\bigr)
    \nonumber\\
    &+\sum_{j=a}^{k-1}
       \mathbb E|g(Y_j,Y_{j-M},r_j)\Delta B_j|^2
    +2\mathbb E\max_{a\le\ell\le k}
       \left|
       \sum_{j=a}^{\ell-1}
       Y_j^Tg(Y_j,Y_{j-M},r_j)\Delta B_j
       \right|.
    \label{eq:segment-maximum-preliminary}
\end{align}
Equations \eqref{eq:segment-nodal-bound} and
\eqref{eq:segment-diffusion-growth}, together with
$(k-a)h\le\tau$, imply that
\begin{align}
    \mathbb E\max_{a\le\ell\le k}|Y_\ell|^2
    \le{}&
    C(1+\|\xi\|^2)
    +2\mathbb E\max_{a\le\ell\le k}
       \left|
       \sum_{j=a}^{\ell-1}
       Y_j^Tg(Y_j,Y_{j-M},r_j)\Delta B_j
       \right|.
    \label{eq:segment-maximum-martingale}
\end{align}
Define the continuous local martingale term
$$
    \mathcal M(t)
    =
    \int_{t_a}^{t}
    \sum_{j=a}^{k-1}
    \mathbf 1_{(t_j,t_{j+1}]}(s)
    Y_j^Tg(Y_j,Y_{j-M},r_j)\,\mathrm dB(s).
$$
for $t_a\le t\le t_k$.
At the grid points,
\[
    \mathcal M(t_\ell)
    =
    \sum_{j=a}^{\ell-1}
    Y_j^Tg(Y_j,Y_{j-M},r_j)\Delta B_j.
\]
Applying the Burkholder--Davis--Gundy inequality, followed by Young's
inequality, gives
\begin{align*}
    2\mathbb E\max_{a\le\ell\le k}
       |\mathcal M(t_\ell)|
    &\le
    C\mathbb E
    \left(
        h\sum_{j=a}^{k-1}
        |Y_j^Tg(Y_j,Y_{j-M},r_j)|^2
    \right)^{1/2}
    \\
    &\le
    C\mathbb E
    \left[
        \left(\max_{a\le\ell\le k}|Y_\ell|^2\right)^{1/2}
        \left(
            h\sum_{j=a}^{k-1}
            |g(Y_j,Y_{j-M},r_j)|^2
        \right)^{1/2}
    \right]
    \\
    &\le
    \frac12\mathbb E\max_{a\le\ell\le k}|Y_\ell|^2
    +Ch\sum_{j=a}^{k-1}
      \mathbb E|g(Y_j,Y_{j-M},r_j)|^2
    \\
    &\le
    \frac12\mathbb E\max_{a\le\ell\le k}|Y_\ell|^2
    +C(1+\|\xi\|^2).
\end{align*}

Substituting this estimate into
\eqref{eq:segment-maximum-martingale} and absorbing the
maximum term into the left-hand side, we conclude that
\[
    \mathbb E\|Y_{t_k}^{\hat\xi,i_0}\|^2=\mathbb E\max_{k-M\le\ell\le k}|Y_\ell|^2\le \mathbf1_{\{k<M\}}\|\hat\xi\|^2+\mathbb E\max_{a\le\ell\le k}|Y_\ell|^2
    \le C(1+\|\xi\|^2).
\]
This proves \eqref{eq:uniform-second-moment-result}.
\end{proof}

\subsection{The Proof of Lemma \ref{lem:asymptotic-attractivity}}
\begin{proof}
Let the two numerical solutions start from the same regime $i_0$ and be driven by the same Brownian motion and the same Markov chain. Set
\[
Z_k=Y_k^{\hat\xi,i_0}-Y_k^{\hat\eta,i_0},
\qquad k\ge-M,
\]
and for $k\ge0$, let
\begin{align*}
\Delta g_k
=&g(Y_k^{\hat\xi,i_0},Y_{k-M}^{\hat\xi,i_0},r_k)
-g(Y_k^{\hat\eta,i_0},Y_{k-M}^{\hat\eta,i_0},r_k).
\end{align*}
By Assumption~\ref{ass:S} and the initial conditions,
\[
|\Delta g_k|^2
\le L(|Z_k|^2+|Z_{k-M}|^2),
\qquad
|Z_j|\le\|\xi-\eta\|,\quad -M\le j\le0.
\]
Throughout the proof, $C$ denotes a positive constant that may change
from line to line but is independent of $h,M,k,\xi,\eta$ and $i_0$.

Subtracting the two schemes, taking the inner product with
$Z_{k+1}$, and applying Assumption~\ref{ass:S} and Young's inequality,
we obtain
\begin{align*}
    |Z_{k+1}|^2 \le
\frac{
1}{
1-(2\alpha_{r_k}+\beta_{r_k}+\lambda/8)h
}\Bigl(|Z_k+\Delta g_k\Delta B_k|^2
+\beta_{r_k}h|Z_{k+1-M}|^2
\Bigr).
\end{align*}

Since
\[
\mathbb E\bigl(
|Z_k+\Delta g_k\Delta B_k|^2
\mid\mathcal F_{t_k}
\bigr)
=|Z_k|^2+h|\Delta g_k|^2,
\]
the same resolvent and Taylor estimates give, for sufficiently
small $h$,
\begin{align*}
\mathbb E\bigl(|Z_{k+1}|^2\mid\mathcal F_{t_k}\bigr)
&\le
\left[
1+\left(2\alpha_{r_k}+\beta_{r_k}
+2L+\frac{\lambda}{4}\right)h
\right]|Z_k|^2
\\
&\quad+
\left(\beta_{r_k}+\frac{\lambda}{16}\right)
h|Z_{k+1-M}|^2
+\left(2L+\frac{\lambda}{16}\right)h|Z_{k-M}|^2.
\end{align*}
Here we used
$|\Delta g_k|^2\le2L(|Z_k|^2+|Z_{k-M}|^2)$
to retain the coefficients of the preceding proof.

Next, use $V(x,i)=\varphi_i|x|^2$.
Under the joint natural filtration, $Z_{k+1}$ and $r_{k+1}$
are conditionally independent given $\mathcal F_{t_k}$.
Thus
\[
\mathbb E\bigl(
\varphi_{r_{k+1}}|Z_{k+1}|^2\mid\mathcal F_{t_k}
\bigr)
=\sum_{j=1}^{N}\varphi_jp_{r_kj}(h)
\mathbb E\bigl(|Z_{k+1}|^2\mid\mathcal F_{t_k}\bigr).
\]
Applying the same estimates for $J_1,J_2,J_3$ as in the preceding
proof, and decreasing $\bar h$ if necessary, yields
\begin{align}
\mathbb E[\varphi_{r_{k+1}}|Z_{k+1}|^2]
-\mathbb E[\varphi_{r_k}|Z_k|^2]
&\le
\left[
-1+\frac{3\lambda}{8}\bar\varphi
-(\underline\beta+2L)\underline\varphi
\right]h\,\mathbb E|Z_k|^2
\nonumber\\
&\quad+
\left(\bar\beta+\frac{\lambda}{8}\right)
\bar\varphi h\,\mathbb E|Z_{k+1-M}|^2
+
\left(2L+\frac{\lambda}{8}\right)
\bar\varphi h\,\mathbb E|Z_{k-M}|^2.
\label{eq:L2-weighted}
\end{align}

Multiplying \eqref{eq:L2-weighted} by
$e^{\varepsilon t_{k+1}}$, using
$1-e^{-\varepsilon h}\le\varepsilon h$, and summing from
$j=0$ to $k$, we proceed exactly as in the preceding proof.
Shifting the two delay sums by $M-1$ and $M$, respectively,
and using $Mh=\tau$, we obtain
\begin{align*}
&e^{\varepsilon t_{k+1}}
\mathbb E[\varphi_{r_{k+1}}|Z_{k+1}|^2]
\le
J_5(\varepsilon)h
\sum_{j=0}^{k}e^{\varepsilon t_{j+1}}\mathbb E|Z_j|^2
+
\left[
\bar\varphi+
\tau e^{\varepsilon\tau}
\left(\bar\beta+2L+\frac{\lambda}{4}\right)\bar\varphi
\right]\|\xi-\eta\|^2,
\end{align*}
where, with the same functions $J_5,J_6$,
\begin{align*}
J_5(\varepsilon)\le J_6(\varepsilon)
={}&-1+\frac{3\lambda}{8}\bar\varphi
-(\underline\beta+2L)\underline\varphi
+\varepsilon\bar\varphi
+e^{\varepsilon\tau}
\left(\bar\beta+2L+\frac{\lambda}{4}\right)\bar\varphi.
\end{align*}
The assumed inequality implies
\begin{align*}
J_6(0)
={}&-1+\frac{5\lambda}{8}\bar\varphi
+(-\underline\beta\underline\varphi
+\bar\beta\bar\varphi)
+2L(-\underline\varphi+\bar\varphi)
\\
\le&-1+\frac{7\lambda}{8}\bar\varphi<0.
\end{align*}
Hence there exists $\bar\varepsilon>0$, independent of
$h,M,k,\xi,\eta,i_0$, such that
$J_5(\bar\varepsilon)\le J_6(\bar\varepsilon)<0$.
Consequently,
\begin{equation}\label{eq:L2-nodal}
\mathbb E|Z_j|^2
\le Ce^{-\bar\varepsilon t_j}\|\xi-\eta\|^2,
\qquad j\ge-M,
\end{equation}
where the estimate for $-M\le j\le0$ follows directly
from the initial conditions.

It remains to estimate the numerical segments.
Fix $k\ge0$ and set $a=(k-M)\vee0$.
The same discrete energy identity as in the preceding proof gives
\begin{align*}
|Z_{j+1}|^2-|Z_j|^2
\le{}&
Ch(|Z_{j+1}|^2+|Z_{j+1-M}|^2)
+|\Delta g_j\Delta B_j|^2
+2Z_j^T\Delta g_j\Delta B_j.
\end{align*}
Summing over the window and taking the maximum and expectations,
we obtain
\begin{align}
\mathbb E\max_{a\le\ell\le k}|Z_\ell|^2
\le{}&
Ce^{-\bar\varepsilon t_k}\|\xi-\eta\|^2
+2\mathbb E\max_{a\le\ell\le k}
\left|
\sum_{j=a}^{\ell-1}Z_j^T\Delta g_j\Delta B_j
\right|.
\label{eq:L2-window}
\end{align}
Indeed, $(k-a)h\le\tau$, all relevant node times are at least
$t_k-2\tau$, and \eqref{eq:L2-nodal} implies
\[
\mathbb E|Z_a|^2+
h\sum_{j=a}^{k-1}
\left(
\mathbb E|Z_{j+1}|^2+
\mathbb E|Z_{j+1-M}|^2+
\mathbb E|\Delta g_j|^2
\right)
\le Ce^{-\bar\varepsilon t_k}\|\xi-\eta\|^2.
\]

Applying the BDG inequality to the piecewise constant
stochastic-integral representation of the martingale sum,
followed by Young's inequality, yields
\begin{align*}
2\mathbb E\max_{a\le\ell\le k}
\left|
\sum_{j=a}^{\ell-1}Z_j^T\Delta g_j\Delta B_j
\right|
&\le
C\mathbb E
\left[
\left(\max_{a\le\ell\le k}|Z_\ell|^2\right)^{1/2}
\left(h\sum_{j=a}^{k-1}|\Delta g_j|^2\right)^{1/2}
\right]
\\
&\le
\frac12\mathbb E\max_{a\le\ell\le k}|Z_\ell|^2
+Ch\sum_{j=a}^{k-1}\mathbb E|\Delta g_j|^2
\\
&\le
\frac12\mathbb E\max_{a\le\ell\le k}|Z_\ell|^2
+Ce^{-\bar\varepsilon t_k}\|\xi-\eta\|^2.
\end{align*}
Substituting into \eqref{eq:L2-window} and absorbing gives
\[
\mathbb E\max_{a\le\ell\le k}|Z_\ell|^2
\le Ce^{-\bar\varepsilon t_k}\|\xi-\eta\|^2.
\]

Finally, $\mathbf1_{\{k<M\}}\le e^{\bar\varepsilon(\tau-t_k)}$.
By linear interpolation,
\begin{align*}
\E\|Y_{t_k}^{\hat\xi,i_0}-Y_{t_k}^{\hat\eta,i_0}\|^2
&=\E\max_{k-M\le \ell\le k}|Z_\ell|^2
\le \mathbf1_{\{k<M\}}\|\hat\xi-\hat\eta\|^2+\mathbb E\max_{a\le\ell\le k}|Z_\ell|^2
\le
Ce^{-\bar\varepsilon t_k}\|\xi-\eta\|^2.
\end{align*}

\end{proof}

\subsection{The Proof of Lemma \ref{lem:attractivity-auxiliary}}
\begin{proof}
In this proof, for any $k\in\N$, let
\[
 \mathcal F_{t_k}
 =\sigma\bigl(B(s),\,0\le s\le t_k\bigr)
 \vee\sigma\bigl((r_\ell^{i_0},r_\ell^{j_0}),\,0\le\ell\le k\bigr)
 \vee\mathcal N .
\]
Define a stopping time 
\begin{align*}
    \delta_{i_0,j_0} = \inf\{k\ge0:r_k^{i_0}=r_k^{j_0}\}.
\end{align*}
Since $\mathbb S$ is finite and $\Gamma$ is irreducible,
there exists a constant $\rho>0$ such that
\begin{equation}\label{eq:meeting-time}
 \mathbb P(\delta_{i_0,j_0}>k)\le Ce^{-\rho t_k},
 \qquad k\ge0.
\end{equation}
By H\"older's inequality, Lemma~\ref{lem:uniform-boundedness}
and \eqref{eq:meeting-time}, we have
\begin{align}
 \E\left(
 \mathbf1_{\left\{\delta_{i_0,j_0}>\left[\frac{k}{2}\right]\right\}}
 \|Y_{t_k}^{\hat\xi,i_0} -Y_{t_k}^{\hat\eta,j_0}\|^q\right)
 \le & \left(\E\|Y_{t_k}^{\hat\xi,i_0} -Y_{t_k}^{\hat\eta,j_0}\|^2 \right)^{\frac q2}
 \left(\mathbb P\Bigl(\delta_{i_0,j_0} >\Bigl[\frac{k}{2}\Bigr] \Bigr) \right)^{1-\frac q2}
 \nonumber\\
 \le &
 C\left(\E\|Y_{t_k}^{\hat\xi,i_0}\|^2
 +\E\|Y_{t_k}^{\hat\eta,j_0}\|^2\right)^{\frac q2}
 e^{-\frac{2-q}{4}\rho t_{k}}
 \nonumber\\
 \le &
 C(1+\|\xi\|^q+\|\eta\|^q)
 e^{-\frac{2-q}{4}\rho t_k}.
 \label{eq:coupling-1}
\end{align}

On ${\left\{\delta_{i_0,j_0}\le\left[\frac{k}{2}\right]\right\}}$, we have
$r_{[k/2]}^{i_0}=r_{[k/2]}^{j_0}$.
By the time-homogeneous Markov property,
Lemmas~\ref{lem:asymptotic-attractivity} and~\ref{lem:uniform-boundedness},
we obtain
\begin{align}
 \E\left(
 \mathbf1_{\left\{\delta_{i_0,j_0}\le\left[\frac{k}{2}\right]\right\}}
 \|Y_{t_k}^{\hat\xi,i_0} -Y_{t_k}^{\hat\eta,j_0}\|^q\right)
 =&
 \E\left[
 \mathbf1_{\left\{\delta_{i_0,j_0}\le\left[\frac{k}{2}\right]\right\}}
 \E\left(
 \|Y_{t_k}^{\hat\xi,i_0} -Y_{t_k}^{\hat\eta,j_0}\|^q \mid\mathcal F_{t_{[k/2]}}\right)\right]
 \nonumber\\
 \le &
 \E\left[
 \mathbf1_{\left\{\delta_{i_0,j_0}\le\left[\frac{k}{2}\right]\right\}}
 \left(\E\left(
 \|Y_{t_k}^{\hat\xi,i_0}-Y_{t_k}^{\hat\eta,j_0}\|^2
 \mid\mathcal F_{t_{[k/2]}}\right)\right)^{\frac q2}
 \right]
 \nonumber\\
 \le &
 Ce^{-\frac q2\bar\varepsilon(t_k-t_{[k/2]})}
 \E\left(
 \mathbf1_{\left\{\delta_{i_0,j_0}\le\left[\frac{k}{2}\right]\right\}}
 \|Y_{t_{[k/2]}}^{\hat\xi,i_0}
 -Y_{t_{[k/2]}}^{\hat\eta,j_0}\|^q\right)
 \nonumber\\
 \le &
 Ce^{-\frac q4\bar\varepsilon t_k}
 \left(\E\|Y_{t_{[k/2]}}^{\hat\xi,i_0}\|^2
 +\E\|Y_{t_{[k/2]}}^{\hat\eta,j_0}\|^2
 \right)^{\frac q2}
 \nonumber\\
 \le &
 C(1+\|\xi\|^q+\|\eta\|^q)
 e^{-\frac q4\bar\varepsilon t_k}.
 \label{eq:coupling-2}
\end{align}

Combining \eqref{eq:coupling-1} and
\eqref{eq:coupling-2} yields
\begin{align*}
 \E\|Y_{t_k}^{\hat\xi,i_0}
 -Y_{t_k}^{\hat\eta,j_0}\|^q
 \le C(1+\|\xi\|^q+\|\eta\|^q)e^{-\zeta t_k},
\end{align*}
where
\[
 \zeta=\frac{2-q}{4}\rho
 \wedge\frac q4\bar\varepsilon.
\]
This completes the proof.
\end{proof}

\subsection{The Proof of Theorem \ref{thm:main}}
\begin{proof}

Take $\bar h$ as in Lemmas~\ref{lem:uniform-boundedness}--\ref{lem:attractivity-auxiliary}
and fix $h=\tau/M\in(0,\bar h)$. For any initial data $(\xi,i_0)\in\mathcal C_\tau\times\mathbb S$,
by Lemma~\ref{lem:uniform-boundedness} and Chebyshev's inequality,
\[
 \sup_{k\ge0}\mathbb P\bigl(\|Y_{t_k}^{\hat\xi,i_0}\|>R\bigr)
 \le \frac{C(1+\|\xi\|^2)}{R^2}.
\]
Thus $\{\mathcal L(Y_{t_k}^{\hat\xi,i_0},r_k^{i_0})\}_{k\ge0}$ is tight and has a subsequence converging weakly to some $\hat\mu_{Mh}\in\mathcal P_{d,2}(\mathcal C_\tau\times\mathbb S)$.
Under the coupling of Lemma~\ref{lem:attractivity-auxiliary}, \eqref{eq:meeting-time} gives
\begin{equation}\label{eq:main-1}
 \mathbb P(r_k^{i_0}\ne r_k^{j_0})=\mathbb P(\delta_{i_0,j_0}>k)\le Ce^{-\rho t_k},
 \qquad k\ge0.
\end{equation}
Therefore, for $1\le q<2$, by \eqref{eq:joint-coupling} and
\eqref{eq:main-1}, we have
\begin{align}
 W_q^q\left(\mathcal L(Y_{t_k}^{\hat\xi,i_0},r_k^{i_0}),
              \mathcal L(Y_{t_k}^{\hat\eta,j_0},r_k^{j_0})\right)
 \le & 2^{q-1}\left(
 \E\|Y_{t_k}^{\hat\xi,i_0}-Y_{t_k}^{\hat\eta,j_0}\|^q
 +\mathbb P(r_k^{i_0}\ne r_k^{j_0})\right)
 \nonumber\\
 \le & C(1+\|\xi\|^q+\|\eta\|^q)e^{-\zeta t_k},
 \label{eq:main-2}
\end{align}
where $\zeta\le\rho$ by Lemma~\ref{lem:attractivity-auxiliary}.
By the Chapman--Kolmogorov equation and
Lemma~\ref{lem:uniform-boundedness}, for any $k,\ell\ge0$,
\begin{align*}
 W_q^q\left(\mathcal L(Y_{t_k}^{\hat\xi,i_0},r_k^{i_0}),
              \mathcal L(Y_{t_{k+\ell}}^{\hat\xi,i_0},r_{k+\ell}^{i_0})\right)
 &=
 W_q^q\left(\mathcal L(Y_{t_k}^{\hat\xi,i_0},r_k^{i_0}),
 \mathcal L(Y_{t_\ell}^{\hat\xi,i_0},r_\ell^{i_0})P_{t_k}^h\right)\\
 &\le
 \sum_{j\in\mathbb S}\int_{\mathcal C_\tau}
 W_q^q\left(\mathcal L(Y_{t_k}^{\hat\xi,i_0},r_k^{i_0}),
              \mathcal L(Y_{t_k}^{\hat\eta,j},r_k^j)\right)
 P_{t_\ell}^h(\hat\xi,i_0;\mathrm d\eta\times\{j\})\\
 &\le
 \sum_{j\in\mathbb S}\int_{\mathcal C_\tau}
 C(1+\|\xi\|^q+\|\eta\|^q)e^{-\zeta t_k}
 P_{t_\ell}^h(\hat\xi,i_0;\mathrm d\eta\times\{j\})\\
 &= C\left(1+\|\xi\|^q+\E\|Y_{t_\ell}^{\hat\xi,i_0}\|^q\right)
 e^{-\zeta t_k}
 \le C(1+\|\xi\|^q)e^{-\zeta t_k}.
\end{align*}
Here we used convexity of $W_q^q$ under mixtures and $\hat\eta=\eta$ almost surely under the transition law from $\hat\xi$.
Thus, letting $\ell\to\infty$, we obtain
\begin{equation}\label{eq:main-3}
 W_q\left(\mathcal L(Y_{t_k}^{\hat\xi,i_0},r_k^{i_0}),\hat\mu_{Mh}\right)
 \le C(1+\|\xi\|)e^{-\frac{\zeta}{q}t_k}
 \longrightarrow0,\qquad k\to\infty.
\end{equation}
namely, $\hat\mu_{Mh}$ is the unique invariant measure of $\mathcal L(Y_{t_k}^{\hat\xi,i_0},r_k^{i_0})$.

Assume $\mu_1,\mu_2\in\mathcal{P}_{d,q}(\mathcal{C}_{\tau}\times \mathbb{S})$ are the invariant measures of $(Y_{t_k}^{\hat\xi,i_0},r_k^{i_0})$ and $(Y_{t_k}^{\hat\eta,j_0},r_k^{j_0})$, respectively;
For any coupling $\nu\in C(\mu_1,\mu_2)$, by invariance and
\eqref{eq:main-2},
\begin{align*}
 W_q^q(\mu_1,\mu_2)
\le &\int_{(\mathcal C_\tau\times\mathbb S)\times (\mathcal C_\tau\times\mathbb S)}
 W_q^q\left(\mathcal L(Y_{t_k}^{\hat\xi,i},r_k^i),
             \mathcal L(Y_{t_k}^{\hat\eta,j},r_k^j)\right)
 \nu\bigl((\dd\xi,i),(\dd\eta,j)\bigr)\\
 \le & Ce^{-\zeta t_k}\int_{(\mathcal C_\tau\times\mathbb S)\times (\mathcal C_\tau\times\mathbb S)}
 (1+\|\xi\|^q+\|\eta\|^q)\,\nu\bigl((\dd\xi,i),(\dd\eta,j)\bigr)
 \longrightarrow0.
\end{align*}
Hence $\mu_1=\mu_2$, and \eqref{eq:main-3} holds with the same
$\hat\mu_{Mh}$ for all initial data.

\end{proof}

\subsection{The Proof of Theorem \ref{thm:measure-convergence}}
\begin{proof}
We use \cite[Lemmas~3.2--3.4 and Theorem~3.5]{LvYouHuMao2026}
with $p=2$, $\bar p=3$, $a_i=\alpha_i+\beta_i/2+L$ and $b_i=\beta_i/2+L$.
Following \cite[Theorem~3.6]{LiMaYangYuan2018}, fix $\varepsilon>0$,
by Theorem~\ref{thm:main},
\begin{align}
 &W_q\left(\mathcal L(X_{t_k}^{0,i_0},r^{i_0}(t_k)),\mu_\tau\right)
 +W_q\left(\mathcal L(Y_{t_k}^{0,i_0},r_k^{i_0}),\hat\mu_{Mh}\right)
\le Ce^{-\frac{\zeta}{q} t_k}<\frac{\varepsilon}{2},
 \label{eq:mixing-sum}
\end{align}
holds for $k=\ell M$ with $\ell$ sufficiently large, 
where $\zeta/q$ is a common exponential rate.
Use the same $B$ and $r_j=r(t_j)$. 
For fixed $t_k=\ell\tau$, following the argument of
\cite[Lemmas~4.7--4.8]{Zhou2015} and using
\eqref{eq:second-moment-segment}, we have
\[
 \|X_{t_k}^{0,i_0}-Y_{t_k}^{0,i_0}\|
 \xrightarrow{\mathbb P}0,\qquad h\to0.
\]
Moreover, by Lemma~\ref{lem:uniform-boundedness} and
\cite[Lemma~3.2]{LvYouHuMao2026},
\[
 \E\|X_{t_k}^{0,i_0}-Y_{t_k}^{0,i_0}\|^2\le C.
\]
Thus, by uniform integrability, for $1\le q<2$ and
sufficiently small $h$,
\begin{align*}
 W_q\left(\mathcal L(X_{t_k}^{0,i_0},r^{i_0}(t_k)),
            \mathcal L(Y_{t_k}^{0,i_0},r_k^{i_0})\right)
 \le
 \left(\E\|X_{t_k}^{0,i_0}-Y_{t_k}^{0,i_0}\|^q\right)^{1/q}
 <\frac{\varepsilon}{2}.
\end{align*}
Together with \eqref{eq:mixing-sum} and the triangle inequality,
this yields
\begin{align*}
     W_q(\mu_\tau,\hat\mu_{Mh})
     <&W_q\left(\mathcal L(X_{t_k}^{0,i_0},r^{i_0}(t_k)),\mu_\tau\right)
 +W_q\left(\mathcal L(Y_{t_k}^{0,i_0},r_k^{i_0}),\hat\mu_{Mh}\right)\\
 &+W_q\left(\mathcal L(X_{t_k}^{0,i_0},r^{i_0}(t_k)),
            \mathcal L(Y_{t_k}^{0,i_0},r_k^{i_0})\right)\\
 <&\frac{\varepsilon}{2}+\frac{\varepsilon}{2}
 =\varepsilon.
\end{align*}
Thus,
\[
 \lim_{h\to0}W_q(\mu_\tau,\hat\mu_{Mh})=0.
\]
The first assertion follows by the triangle inequality.

Under \eqref{eq:polynomial-difference}, applying the BDG and discrete
Gronwall inequalities to the error in \eqref{eq:scheme} gives
$$\E\max_{0\le j\le k}|X^{0,i_0}(t_j)-Y_j^{0,i_0}|^2\le Ce^{\nu t_k}h$$
for some positive constant $\nu$.
For $b>2$, the $L^b$ oscillation on each step is at most
$Ce^{\nu t_k}h^{1/2}$. Hence, with $\theta=1/2-1/b$,
\[
 \bigl(\E\|X_{t_k}^{0,i_0}-Y_{t_k}^{0,i_0}\|^q\bigr)^{1/q}
 \le Ce^{\nu t_k}(1+M^{1/b})h^{1/2}\le Ce^{\nu t_k}h^\theta .
\]
Taking $k=[-\theta\log h/((\nu+\zeta/q)h)]$ in the exponential
bound of \eqref{eq:mixing-sum}, we obtain
\[
 W_q(\mu_\tau,\hat\mu_{Mh})
 \le C\bigl(e^{-\zeta kh/q}+e^{\nu kh}h^\theta\bigr)
 \le Ch^\gamma,\qquad \gamma=\frac{\theta\zeta}{q\nu+\zeta}.
 \qedhere
\]
\end{proof}

\section{Numerical examples}
\label{sec:NE}

Consider a scalar nonlinear SDDE \eqref{eq:sde} with
$\Scat=\{1,2\}$ and
$\Gamma = \left( \begin{array}{cc} -3 & 3 \\ 1 & -1 \end{array} \right)$. And
\begin{equation}
  \begin{cases}
    F (x, 1) = 0.1 + 0.5 x & D (y, 1) =0.1 y, \\ 
    F (x, 2) = 0.1 - 2 x - x^3 & D (y, 2) = 0.1 y.
  \end{cases}
\end{equation}
So coefficients $f(x,y,i)$ are given by
\begin{equation}
\begin{aligned}
  f(x,y,1) &= F(x,1)+D(y,1) = 0.1+0.5x+0.1y, \\
  f(x,y,2) &= F(x,2)+D(y,2) = 0.1-2x-x^3+0.1y.
\end{aligned}
\end{equation}
And coefficients $g(x,y,i)$ are given by
\begin{gather}
  g(x, y, 1) = 0.4 + 0.1x + 0.02y, \qquad g(x, y, 2) = 0.4 + 0.2x + 0.02y.
\end{gather}
It can be verified directly that 
Assumption \eqref{ass:A1}, \eqref{ass:S} and \eqref{ass:A3} are satisfied 
with 
\[
H_d = ( 2 + 3 d^2 )^2 + 1 = 9 d^4 + 12 d^2 + 5, \   d \in \mathbb{Z}_{> 0}
\]
and $\alpha_1 = 0.5, \alpha_2 = -2, \beta_1 = \beta_2 = 0.1, L = 0.0404$ and 
$\Psi = \left( \begin{array}{cc} 1.6384 & -3.0000 \\ -1.0000 & 4.6384 \end{array} \right)$.
It can be seen that $\lvert \Psi \rvert > 0$ and all diagonal elements are positive; hence $\Psi$ is a nonsingular $M$-matrix, and
$\varphi=\Psi^{-1}(1,1)'=(1.6607, 0.5736)'$.

We can also consider a vector-valued nonlinear SDDE \eqref{eq:sde} 
with $\Scat=\{1,2\}$ and
$\Gamma = \left( \begin{array}{cc} -3 & 3 \\ 1 & -1 \end{array} \right)$. 
Letting $x = \left( \begin{array}{c} x_1 \\ x_2 \end{array} \right), y = \left( \begin{array}{c} y_1 \\ y_2 \end{array} \right)$, 
we set 
\begin{equation}
  \begin{cases}
    F (x, 1) = \left( \begin{array}{c} 0.1 + 0.5 x_1 - 1.5 x_2 \\ 0.1 + 0.5 x_2 + 1.5 x_1 \end{array} \right) & D (y, 1) = \left( \begin{array}{c} 0.05 y_1 - 0.1 y_2 \\ 0.1 y_1 - 0.05 y_2 \end{array} \right)\\ 
    F (x, 2) = \left( \begin{array}{c} 0.1 - 2 x_1 - 1.5 x_1^3 \\ 0.1 - 2x_2 - 0.5 x_2^3 \end{array} \right) & D (y, 2) = \left( \begin{array}{c} -0.15 y_2 \\ 0.15 y_1 \end{array} \right).
  \end{cases}
\end{equation}
So coefficients $f(x,y,i)$ are given by
\begin{equation}
\begin{aligned}
  f(x,y,1) &= F(x,1)+D(y,1) = \left( \begin{array}{c} 0.1 + 0.5 x_1 - 1.5 x_2 + 0.05 y_1 - 0.1 y_2 \\ 0.1 + 0.5 x_2 + 1.5 x_1 + 0.1 y_1 - 0.05 y_2 \end{array} \right), \\
  f(x,y,2) &= F(x,2)+D(y,2) = \left( \begin{array}{c} 0.1 - 2 x_1 - 1.5 x_1^3 -0.15 y_2 \\ 0.1 - 2x_2 - 0.5 x_2^3 + 0.15 y_1 \end{array} \right).
\end{aligned}
\end{equation}
And coefficients $g(x,y,i)$ are given by
\begin{equation}
\begin{gathered}
  g(x, y, 1) = \left( \begin{array}{cc} 0.4 + 0.1 x_1 - 0.03 y_2 & -0.08 \\ 0.08 & 0.4 + 0.1 x_2 + 0.03 y_1 \end{array} \right) \\ 
  g(x, y, 2) = \left( \begin{array}{cc} 0.5 + 0.15 x_1 - 0.05 x_2 - 0.02 y_1  & 0 \\ 0 & 0.5 + 0.15 x_2 + 0.05 x_1 + 0.02 y_1 \end{array} \right).
\end{gathered}
\end{equation}
It can be verified directly that 
Assumption \eqref{ass:A1}, \eqref{ass:S} and \eqref{ass:A3} are satisfied 
with 
\[
H_d = 2 \left( 2 + 4.5 d^2 \right)^2 + 1 = 40.5 d^4 + 36 d^2 + 9, \   d \in \mathbb{Z}_{> 0}
\]
and $\alpha_1 = 0.5, \alpha_2 = -2, \beta_1 = \beta_2 = 0.15, L = 0.0258$ and 
$\Psi = \left( \begin{array}{cc} 1.5968 & -3.0000 \\ -1.0000 & 4.5968 \end{array} \right)$.
It can be seen that $\lvert \Psi \rvert > 0$ and all diagonal elements are positive; hence $\Psi$ is a nonsingular $M$-matrix, and
$\varphi=\Psi^{-1}(1,1)'=(1.7503, 0.5983)'$.

We apply the semi-implicit Euler-Maruyama 
method to these two numerical examples.

\begin{figure}[!htbp]
    \centering
    \begin{minipage}[b]{0.49\textwidth}
        \centering
        \includegraphics[keepaspectratio, scale=0.43]{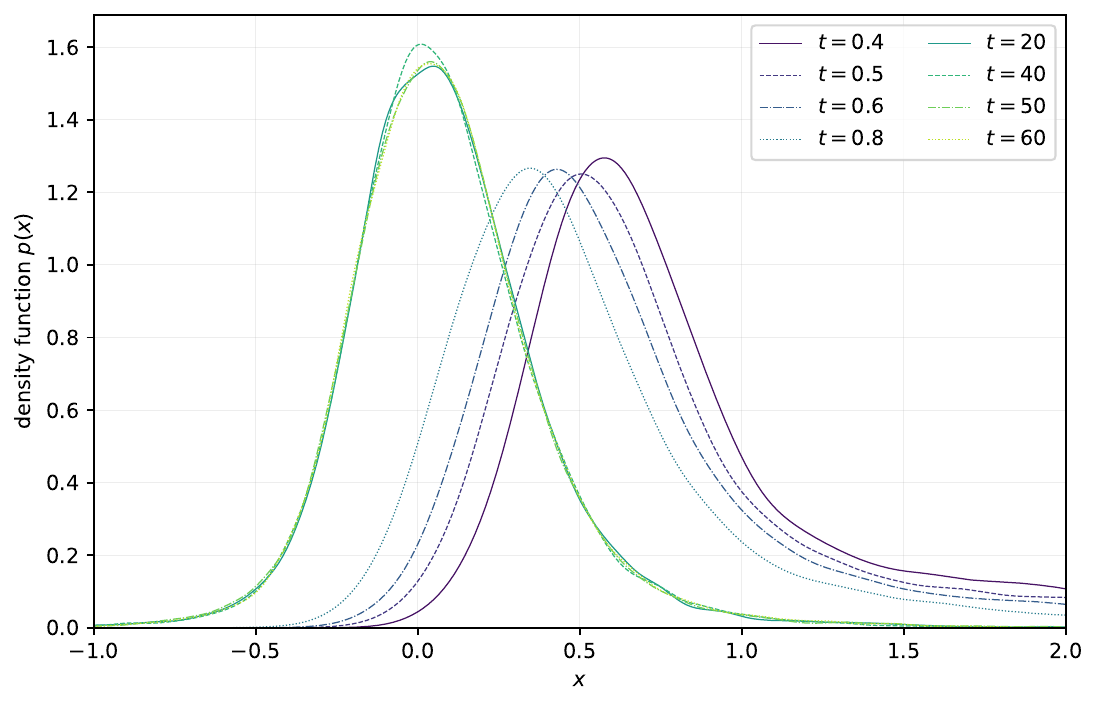}
        \captionof{figure}{}
        \label{fig:fig1}
    \end{minipage}
    \hfill
    \begin{minipage}[b]{0.49\textwidth}
        \centering
        \includegraphics[keepaspectratio, scale=0.43]{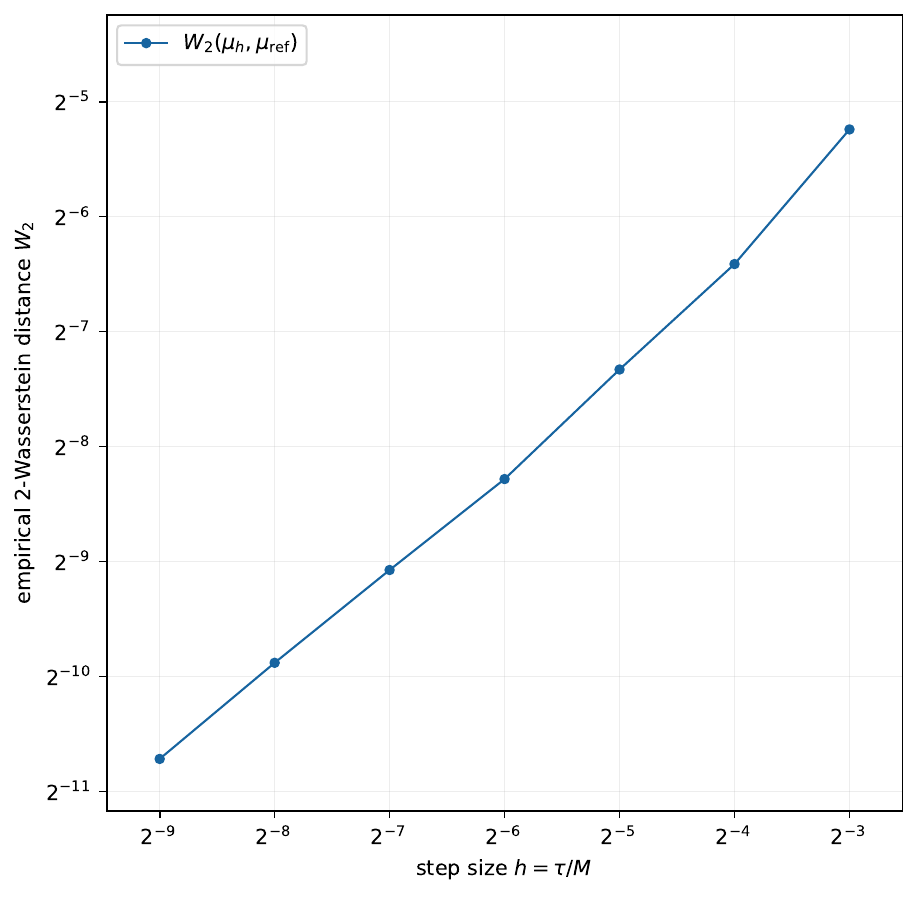}
        \captionof{figure}{}
        \label{fig:fig2}
    \end{minipage}

    \vspace{0.5em}
    
    \begin{minipage}[b]{0.49\textwidth}
        \centering
        \includegraphics[keepaspectratio, scale=0.43]{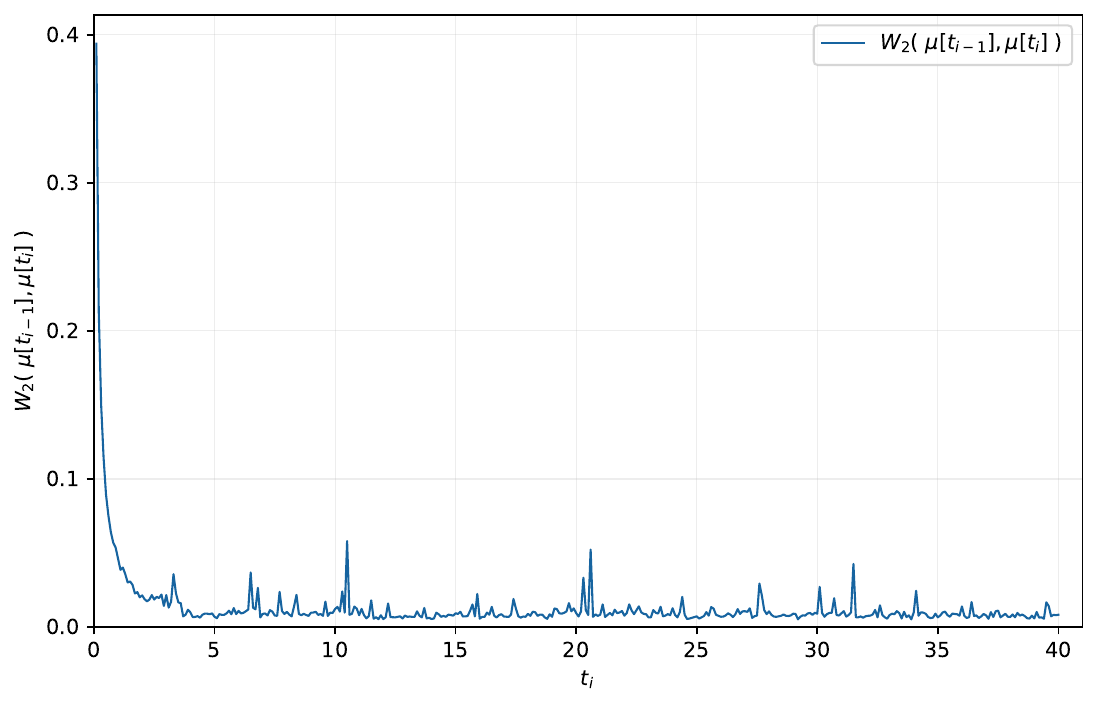}
        \captionof{figure}{}
        \label{fig:fig3}
    \end{minipage}
    \hfill
    \begin{minipage}[b]{0.49\textwidth}
        \centering
        \includegraphics[keepaspectratio, scale=0.20]{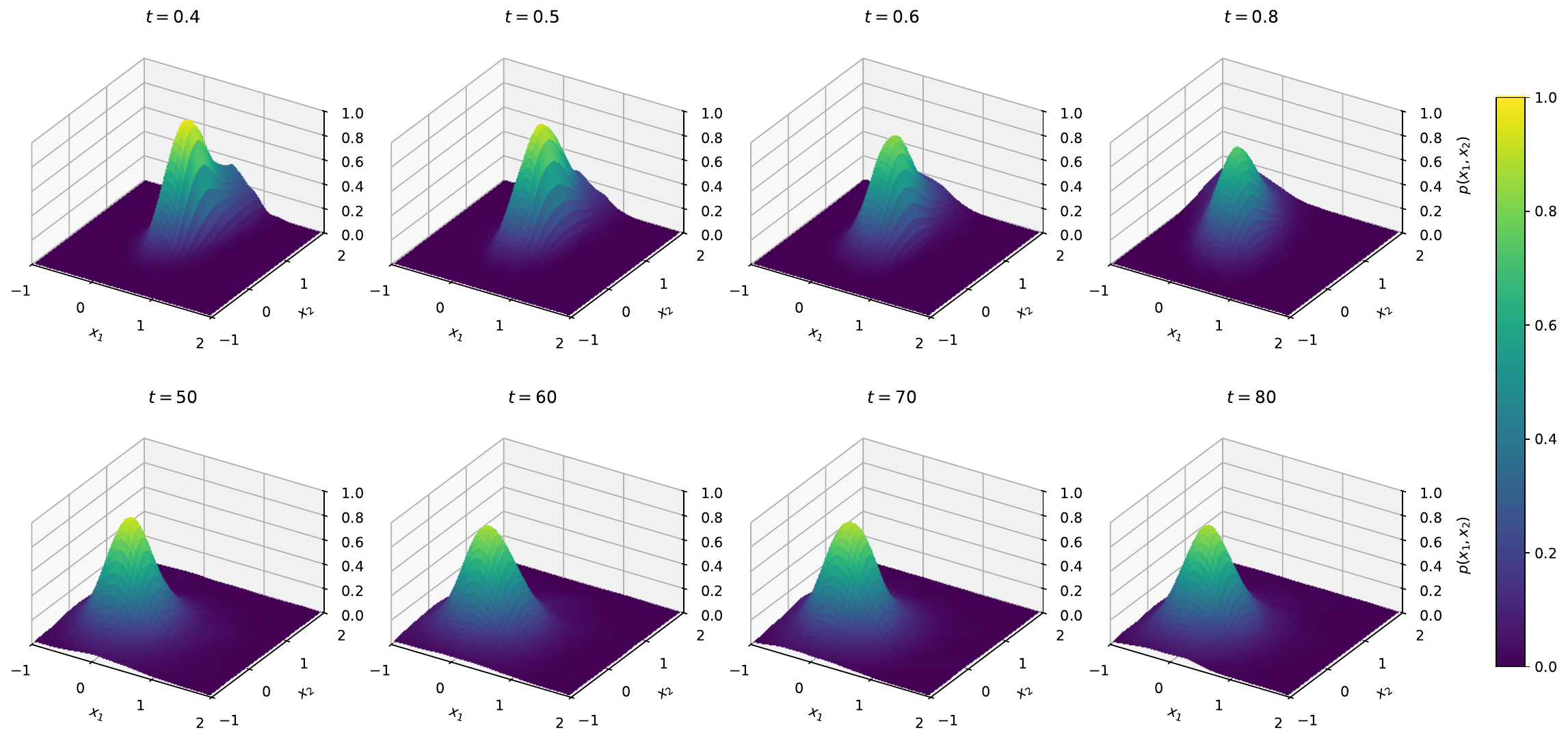}
        \captionof{figure}{}
        \label{fig:fig4}
    \end{minipage}

    \vspace{0.5em}
    
    \begin{minipage}[b]{0.49\textwidth}
        \centering
        \includegraphics[keepaspectratio, scale=0.43]{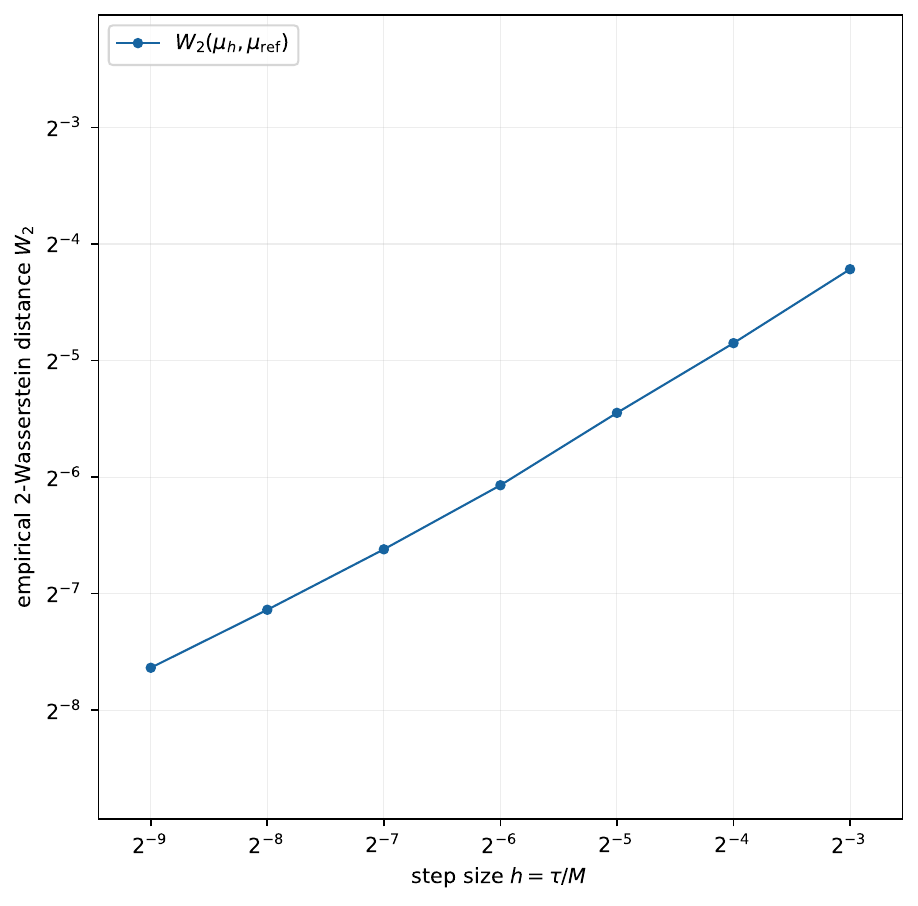}
        \captionof{figure}{}
        \label{fig:fig5}
    \end{minipage}
    \hfill
    \begin{minipage}[b]{0.49\textwidth}
        \centering
        \includegraphics[keepaspectratio, scale=0.43]{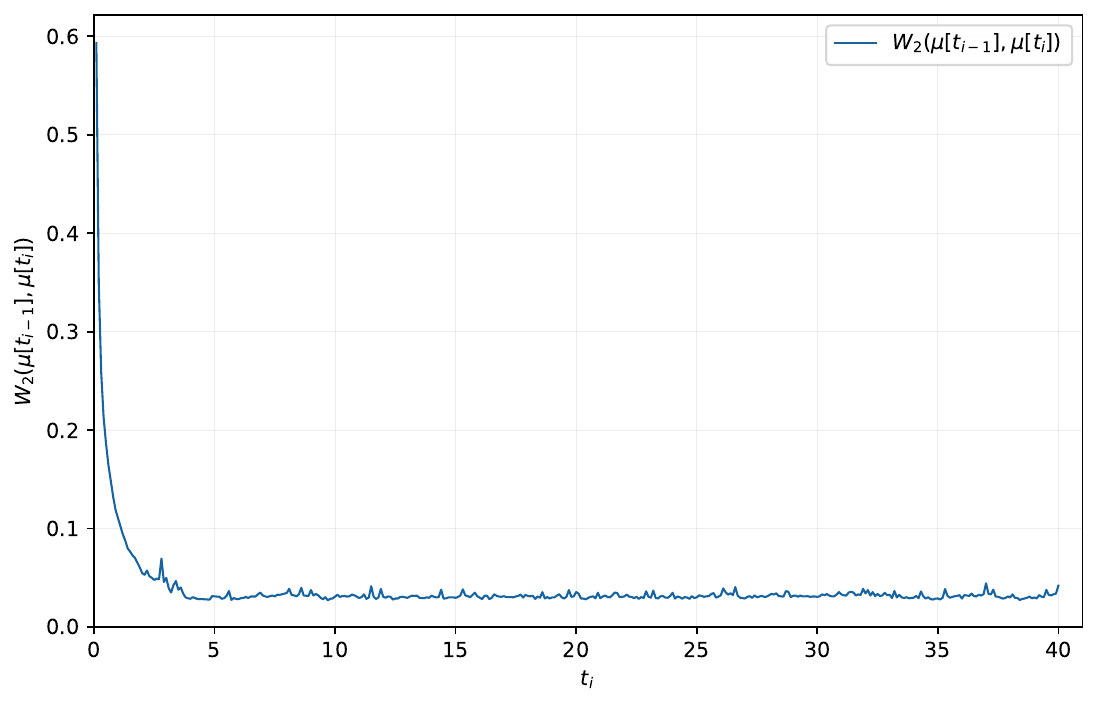}
        \captionof{figure}{}
        \label{fig:fig6}
    \end{minipage}
\end{figure}

For both the scalar and two-dimensional vector examples, 
with delay $\tau = 1.0$ and step size $h = \tfrac{1}{32}$, 
kernel density estimation is applied to $20{,}000$ samples
at each of $8$ selected times; 
Figure \ref{fig:fig1} displays the approximate density curves 
for the numerical solutions of the scalar example at 
$ t = 0.4, 0.5, 0.6, 0.8, 20, 40, 50, 60$, 
while Figure \ref{fig:fig4} displays the 
corresponding approximate density surfaces 
for the two-dimensional vector example at 
$t = 0.4, 0.5, 0.6, 0.8, 50, 60, 70, 80$. It can 
be seen from the figure that, for small $t$, 
the numerical solution at time $t$ has not 
yet reached the stationary distribution, 
whereas for large $t$ the density curves 
almost coincide, and the density surfaces 
become nearly indistinguishable in both 
position and shape, indicating that the 
numerical solution has reached the 
stationary distribution.

Figures \ref{fig:fig2} and \ref{fig:fig5} present the scalar
and two-dimensional vector examples 
with delay $\tau = 1.0$ and $20{,}000$ sample paths respectively.
In both figures, 
the blue polyline represents 
the empirical $2$-Wasserstein distance between
the approximate terminal-time 
distribution at $T = 60.0$ under different step 
sizes $h = \tfrac{1}{2^j}, j \in [ 3 \twodots 9 ]$ and a probability
distribution computed with a finer 
step size $h = \tfrac{1}{2^{11}}$, which can be approximately regarded as 
the stationary distribution of the 
numerical solution. Its definition is as 
follows. For
\begin{equation}
    W_2 ( \mu_h, \mu ) = \left( \min_{\sigma \in S_N}\frac{1}{N} \sum_{i = 1}^N | x_i - y_{\sigma ( i )} |^2 \right)^{\tfrac{1}{2}},
\end{equation}
where $N$ is the number of sample 
paths, $\{ x_i \}_{i \in [N]}$ is 
the sequence of samples at the 
terminal time when the step size is $h$, and $\mu_h$ is 
its approximate distribution; $\{y_i\}_{i \in [N]}$ is 
the sequence of samples 
obtained with a finer step 
size, and $\mu$ is its approximate 
distribution, which we regard as 
the stationary distribution of the numerical 
solution; When $x_i$ and $y_i$ are scalars,
applying the rearrangement inequality yields 
the empirical $2$-Wasserstein distance as
\begin{equation}
    W_2(\mu_h,\mu) = \left( \frac{1}{N} \sum_{i=1}^N \left(x_{\sigma(i)}-y_{\sigma'(i)}\right)^2 \right)^{\tfrac{1}{2}}.
\end{equation}
and $\sigma, \sigma'$ are two 
permutations on $[N]$ that ensure that
the sequences $\{ x_{\sigma( i )} \}_{i \in [ N ]}$ 
and $\{ y_{\sigma' ( i )} \}_{i \in [ N ]}$ are
both monotonically increasing. When 
$x_i, y_i \in \mathbb{R}^d$ with $d>1$, the problem 
of finding a permutation $\sigma \in S_N$ that minimizes
\[
    \frac{1}{N} \sum_{i=1}^N \left| x_i-y_{\sigma(i)} \right|^2
\]
can be reduced to an assignment problem, where the 
elements of the matrix $C=(c_{ij})$ of edge weights for 
the complete bipartite graph are
\[
    c_{ij} = \left| x_i - y_j \right|^2, \   i, j \in [N].
\]
Applying the Hungarian algorithm also known as the 
Kuhn-Munkres algorithm\cite[Section 25.3]{CLRS2022}, 
this problem can be solved
with a worst-case time complexity of $O(N^3)$. 
The above definitions can be referred 
to \cite[Sections 2.2--2.3]{PeyreCuturi2019}.
Both axes in 
Figure \ref{fig:fig2} and Figure \ref{fig:fig5} use
base-$2$ logarithmic scales. It can be seen that, 
as the step size decreases, 
$\log_2 \left( W_2 (\mu_h, \mu_{\mathrm{ref}} ) \right)$
decreases linearly with respect to 
$\log_2 \left( h \right)$. This indicates 
that the probability distribution of the 
numerical solution converges to the stationary distribution.

Figures \ref{fig:fig3} and \ref{fig:fig6} show 
the empirical $2$-Wasserstein distances $W_2 ( \mu[t_{i-1}], \mu[t_i] )$ 
between the probability distributions at adjacent times 
on the grid obtained by uniformly partitioning $[0,40.0]$ 
into intervals of length $0.1$, 
for the scalar example and the two-dimensional vector example, 
respectively, 
with time delay $\tau=1.0$, 
step size $h = \tfrac{\tau}{M} = 0.02$,
terminal time $T=60.0$, and $20{,}000$ sample paths.
As can be seen from the figures,
the curves decay rapidly within a very short initial period
and eventually stabilize near a positive 
number slightly greater than $0$. This indicates 
that the probability distribution of the 
numerical solution converges to the stationary distribution.

\section{Conclusions and further studies}
\label{sec:CFS}
In this paper, we have established the existence and uniqueness
of the invariant measure of the semi-implicit Euler--Maruyama
method for stochastic differential delay equations with Markovian
switching. Moreover, we have proved that the numerical segment
process together with the underlying Markov chain converges
exponentially in distribution to its invariant measure, uniformly
for sufficiently small step sizes. By combining the finite-time
strong convergence of the numerical method with the exponential
stability in distribution of the exact and numerical solutions,
we have established the convergence of the numerical invariant
measure to the underlying invariant measure in the Wasserstein
distance $W_q$ for $1\le q<2$. Furthermore, under an additional
polynomially weighted Lipschitz condition on the drift coefficient
$F$, we have obtained an algebraic rate of convergence.
Determining the optimal convergence rate of the numerical
invariant measure in the Wasserstein distance remains an
interesting problem for future research.


\end{document}